\documentclass[11pt,twoside]{article}
\usepackage[margin=1.3in]{geometry}
\usepackage[T1]{fontenc}

\usepackage{amsfonts,amsmath,amssymb,amsthm,mathtools}
\usepackage{enumitem,times}
\usepackage{needspace}
\usepackage{cite,xcolor}
\usepackage{array,booktabs}
\usepackage[colorlinks,citecolor=violet,linkcolor=teal,urlcolor=teal,hyperfootnotes=false]{hyperref}

\hypersetup{
  pdftitle={Liouville Theorems for Entire 2-Plurisubharmonic Solutions of the k-Hessian Equation},
  pdfauthor={Jiguang Bao, Qinfeng Jiang, Bo Wang}
}

\newcommand{\blfootnote}[1]{%
  \begingroup
  \renewcommand\thefootnote{}\footnotetext{#1}%
  \endgroup
}

\let\oldbibliography\thebibliography
\renewcommand{\thebibliography}[1]{\oldbibliography{#1}\setlength{\itemsep}{0pt}\setlength{\parskip}{1pt}\interlinepenalty=10000}

\newtheorem{theorem}{Theorem}[section]
\newtheorem{corollary}{Corollary}[section]
\newtheorem{lemma}{Lemma}[section]
\newtheorem{proposition}{Proposition}[section]
\theoremstyle{remark}
\newtheorem{remark}{Remark}[section]

\numberwithin{equation}{section}

\newcommand{\R}{\mathbb R}
\newcommand{\G}{\Gamma}
\newcommand{\LL}{\mathcal{L}}
\newcommand{\eps}{\varepsilon}
\newcommand{\e}{\mathrm{e}}
\newcommand{\dd}{\,\mathrm{d}}
\newcommand{\T}{\mathrm{T}}
\newcommand{\loc}{\mathrm{loc}}
\newcommand{\one}{\mathbf{1}}
\newcommand{\abs}[1]{\lvert #1\rvert}
\newcommand{\norm}[1]{\lVert #1\rVert}

\DeclareMathOperator{\Sym}{Sym}
\DeclareMathOperator{\tr}{tr}
\DeclareMathOperator{\diag}{diag}
\DeclareMathOperator{\dist}{dist}

\allowdisplaybreaks[2]
\setlist[enumerate]{leftmargin=*,labelsep=0.6em,itemsep=2pt,topsep=4pt,beginpenalty=10000}
\setlist[itemize]{leftmargin=*,labelsep=0.6em,itemsep=2pt,topsep=4pt}

\title{\textbf{Liouville Theorems for Entire \texorpdfstring{$2$}{2}-Plurisubharmonic\\Solutions of the \texorpdfstring{$k$}{k}-Hessian Equation}}
\author{
  Jiguang Bao\textsuperscript{a}\hspace{2.2em}
  Qinfeng Jiang\textsuperscript{a}\hspace{2.2em}
  Bo Wang\textsuperscript{b}\\[8pt]
  \small\textsuperscript{a}\textit{School of Mathematical Sciences, Beijing Normal University, Beijing 100875, China}\\[2pt]
  \small\textsuperscript{b}\textit{School of Mathematics and Statistics, Beijing Institute of Technology, Beijing 100081, China}
}
\date{}

\begin{document}

\maketitle
\vspace{-2.2em}
\blfootnote{Jiguang Bao is supported by the National Natural Science Foundation of China (No.~12371200) and the Beijing Natural Science Foundation (No.~1254049). Bo Wang is partially supported by the National Natural Science Foundation of China (No.~12671129).}
\blfootnote{\raggedright\textit{Email addresses:} jgbao@bnu.edu.cn (J.~Bao); 202531130031@mail.bnu.edu.cn (Q.~Jiang); wangbo89630@bit.edu.cn (B.~Wang).}

\begin{abstract}
For $2\le k\le n/2$, we prove that every $2$-plurisubharmonic entire $C^2$ solution of $\sigma_k(\lambda(D^2u))=1$ is a quadratic polynomial. The upper bound $k\le n/2$ is sharp, and when $n=2k$, the value $2$ is the maximal integer order of plurisubharmonicity for which rigidity holds. With the exception of $(n,k)=(4,2)$, we establish the same rigidity in this range under a weaker partial-trace condition. We also prove that real-order $s$-plurisubharmonic entire solutions admit an optimal uniform lower bound on the Hessian when $2\le k\le n-1$ and $1<s<n/k$. At the critical order $s=n/k$, every such solution is semiconvex, even though no uniform bound holds across solutions.
\end{abstract}



\section{Introduction}\label{sec:intro}

On its elliptic branch, the $k$-Hessian equation for $u\in C^2(\R^n)$ takes the form
\begin{equation}\label{eq:main-pde}
  \sigma_k\left(\lambda(D^2u)\right)=1 \quad\text{in }\R^n,
  \quad \lambda(D^2u)\in\G_k,
\end{equation}
where $1\le k\le n$ is an integer, $\lambda(D^2u)=(\lambda_1(D^2u),\ldots,\lambda_n(D^2u))\in\R^n$ denotes the eigenvalues of the Hessian matrix $D^2u$ arranged in nonincreasing order $\lambda_1\ge\cdots\ge\lambda_n$, and
\begin{equation*}
  \G_k:=\left\{\mu\in\R^n:\sigma_j(\mu)>0\text{ for }1\le j\le k\right\}
\end{equation*}
is the open G\aa{}rding cone, with
\begin{equation*}
  \sigma_j(\mu):=\sum_{1\le i_1<\cdots<i_j\le n}\mu_{i_1}\cdots\mu_{i_j},
  \quad \mu=(\mu_1,\ldots,\mu_n)\in\R^n,\quad 1\le j\le n.
\end{equation*}
A function $u\in C^2(\R^n)$ satisfying $\lambda(D^2u)\in\G_k$ in $\R^n$ is called \emph{$k$-admissible}. On this cone, the operator $D^2u\mapsto\sigma_k(\lambda(D^2u))^{1/k}$ is smooth, strictly elliptic, and concave \cite{CNS85,Garding59}.

For the Monge--Amp\`ere equation $\det D^2u=1$, corresponding to $k=n$, the classical J\"orgens--Calabi--Pogorelov theorem \cite{Jorgens54,Calabi58,Pogorelov72}, which was extended to viscosity solutions by Caffarelli \cite{Caffarelli95}, states that every convex entire solution on $\R^n$ is a quadratic polynomial.

For $2\le k\le n-1$ and $n\ge2k-1$, real-analytic nonpolynomial entire solutions of \eqref{eq:main-pde} were constructed by Warren \cite[Theorem~1]{Warren16}. For $k=2$ and $n\ge3$, another family of nonpolynomial entire solutions with $\Delta u>0$ was obtained by Li \cite[Theorem~1]{Li21}.
It was conjectured by Chang and Yuan \cite[p.~660]{CY10} that for $2\le k\le n-1$ every semiconvex entire solution of \eqref{eq:main-pde} is a quadratic polynomial. Here semiconvexity means that $\lambda_n(D^2u)\ge -C$ on $\R^n$ for some constant $C\ge0$.

For $k=2$, based on \cite{CY10} and the interior Hessian estimate in \cite{SY20}, Shankar and Yuan \cite[Theorem~1.1]{SY22} resolved this conjecture by proving that every smooth semiconvex entire solution of $\sigma_2(\lambda(D^2u))=1$ in $\R^n$ is a quadratic polynomial for all $n\ge3$.
For higher-order $k$-Hessian equations with $3\le k\le n-1$, Zhou and Zhu \cite[Theorem~1.1]{ZZ26} recently proved without growth assumptions that every convex entire solution of \eqref{eq:main-pde} is quadratic. The semiconvexity conjecture is still open in this range.

Under the two-sided growth bound
\begin{equation*}
  c_1\abs{x}^2\le u(x)\le c_2\abs{x}^2+C \quad\text{on }\{\abs{x}\ge R_0\}
\end{equation*}
with $0<c_1\le c_2$, Wang and Bao \cite[Theorem~1.1]{WB22} proved quadratic rigidity for $C^4$ entire solutions of \eqref{eq:main-pde}. Under the one-sided lower bound $u(x)\ge c\abs{x}^2-C$ with $c>0$, rigidity was obtained for smooth convex solutions by Bao, Chen, Guan, and Ji \cite[Theorem~3.2]{BCGJ03}, under $(k+1)$-convexity by Li, Ren, and Wang \cite{LRW16}, under $\sigma_{k+1}(\lambda(D^2u))\ge -A$ by Chu and Dinew \cite[Corollary~1.3]{CD23}, and for semiconvex solutions with $3\le k\le n-1$ by Zhang \cite[Theorem~1.2]{Zhang25}.
Recently, Wang \cite[Theorem~1.2]{Wang26} established rigidity for smooth $k$-admissible entire solutions when $2\le k\le n-1$ and $2k>n$, and Hu and Jiao \cite[Theorem~1.1]{HJ26} proved rigidity for smooth entire solutions of $\sigma_k(\lambda(D^2u))=1$ for all $2\le k\le n$. Under this lower bound, $u$ attains a global minimum on $\R^n$, where $D^2u\ge0$ and $\sigma_k(\lambda(D^2u))=1$ ensure that $\lambda(D^2u)\in\G_k$, and $k$-admissibility on $\R^n$ then follows by continuity as $\sigma_k$ vanishes on $\partial\G_k$ \cite[Section~4.2]{HJ26}.

Similar Liouville results hold for Hessian quotient equations $\sigma_k(\lambda(D^2u))/\sigma_\ell(\lambda(D^2u))=1$ with $1\le\ell<k\le n$. When $k=n$, Bao, Chen, Guan, and Ji proved quadratic rigidity for smooth strictly convex entire solutions under a quadratic upper bound \cite[Theorem~1.2]{BCGJ03} and settled the case $\ell=n-1$ without growth assumptions \cite[Remark~1.3]{BCGJ03}; Cao and Jiang \cite[Theorem~1.2]{CJ26} recently treated all $1\le\ell\le n-2$ for strictly convex $C^2$ entire solutions. For $k-\ell\in\{1,2\}$, Qiu, Yan, Zhou, and Zhu \cite[Theorem~1.1]{QYZZ26} proved that every smooth, $k$-admissible, semiconvex entire solution of the quotient equation is quadratic. For the special Lagrangian equation $\sum_{i=1}^n\arctan\lambda_i(D^2u)=\Theta$, Yuan \cite[Theorem~1.1]{Yuan06} proved quadratic rigidity at supercritical phases $\abs{\Theta}>(n-2)\frac{\pi}{2}$. At the critical phase $\Theta=(n-2)\frac{\pi}{2}$ in dimension $n\ge3$, the first $n-2$ angles sum to strictly less than $\Theta$, and it follows that $\lambda_{n-1}(D^2u)+\lambda_n(D^2u)>0$. However, nonpolynomial entire solutions were constructed for $n=3$ by Warren \cite[Example~5]{Warren16} and Li \cite[Remark~1]{Li21}, and for $n\ge4$ by Li \cite[Theorem~1.1]{Li26}.

Motivated by this, for $\sigma_k(\lambda(D^2u))=1$ we ask in which dimensions nonnegativity of the sum of the two smallest eigenvalues of $D^2u$ forces quadratic rigidity. For an ordered vector $\mu=(\mu_1,\ldots,\mu_n)\in\R^n$ with $\mu_1\ge\cdots\ge\mu_n$ and an integer $1\le p\le n$, set
\begin{equation*}
  S_p(\mu):=\sum_{i=n-p+1}^n\mu_i.
\end{equation*}
Following Harvey and Lawson \cite{HL09,HL12,HL13}, a function $u\in C^2(\R^n)$ is called \emph{$p$-plurisubharmonic} if $D^2u$ has nonnegative trace on every $p$-plane at each point. Let $P_V$ be the orthogonal projection onto a $p$-plane $V\subset\R^n$. Note that
\begin{equation*}
  \min_{\dim V=p}\tr\left(P_V D^2u\right)=S_p\left(\lambda(D^2u)\right).
\end{equation*}
It follows that $p$-plurisubharmonicity is equivalent to $S_p(\lambda(D^2u))\ge0$ in $\R^n$. The cases $p=1$ and $p=n$ correspond to convexity $\lambda_n(D^2u)\ge0$ and subharmonicity $\Delta u\ge0$, respectively. For $p=2$, this condition is
\begin{equation}\label{eq:2-psh}
  \lambda_{n-1}(D^2u)+\lambda_n(D^2u)\ge0 \quad\text{in }\R^n.
\end{equation}

\begin{theorem}\label{thm:main}
For $2\le k\le n/2$, every $2$-plurisubharmonic entire solution $u\in C^2(\R^n)$ of $\sigma_k(\lambda(D^2u))=1$ is a quadratic polynomial.
\end{theorem}

\begin{remark}\label{rem:sharpness}
For each $k\ge2$, the dimension bound $n\ge2k$ in Theorem~\ref{thm:main} is sharp. Indeed, Warren's nonpolynomial entire solution \cite[Theorem~1]{Warren16} in $\R^{2k-1}$ is strictly $2$-plurisubharmonic by Proposition~\ref{prop:warren-sharpness}\textup{(i)}.

In dimension $2k$, the integer order $2$ is also sharp. By Proposition~\ref{prop:warren-sharpness}\textup{(ii)}, extending Warren's solution to $\R^{2k}$ by one flat variable produces a nonpolynomial entire solution $w$ of \eqref{eq:main-pde} satisfying
\begin{equation*}
  S_p\left(\lambda(D^2w)\right)>0 \quad\text{in }\R^{2k}
\end{equation*}
for every integer $3\le p\le2k$.
\end{remark}

For $n\ge3$ and $\mu_1\ge\cdots\ge\mu_n$, we see from the identity $S_1(\mu)+S_3(\mu)=2S_2(\mu)+(\mu_{n-2}-\mu_{n-1})$ that \eqref{eq:2-psh} implies the weaker condition
\begin{equation}\label{eq:s1-s3}
  \lambda_{n-2}(D^2u)+\lambda_{n-1}(D^2u)+2\lambda_n(D^2u)\ge0 \quad\text{in }\R^n,
\end{equation}
which permits two negative eigenvalues.

\begin{theorem}\label{thm:s1-s3-main}
For $n\ge5$ and $2\le k\le n/2$, every entire solution $u\in C^2(\R^n)$ of $\sigma_k(\lambda(D^2u))=1$ satisfying \eqref{eq:s1-s3} is a quadratic polynomial.
\end{theorem}

\Needspace{5\baselineskip}
\begin{remark}\label{rem:literature-comparison}
For $n\ge k+2$, condition \eqref{eq:s1-s3} does not imply \eqref{eq:2-psh}, even for quadratic solutions. Consider the $n\times n$ diagonal matrix $A_t:=\diag(t,\ldots,t,-1,-1)$. Note that
\begin{equation*}
  \sigma_j\left(\lambda(A_t)\right)=\binom{n-2}{j}t^j+O(t^{j-1})
  \quad\text{as }t\to\infty,\quad 1\le j\le k.
\end{equation*}
Then we have that $\lambda(A_t)\in\G_k$ for all sufficiently large $t>3$. For every $t>3$ with $\lambda(A_t)\in\G_k$, define
\begin{equation}\label{eq:Ht-def}
  Q_t:=\sigma_k\left(\lambda(A_t)\right)^{-1/k}A_t.
\end{equation}
We see that $S_2(\lambda(A_t))=-2<0$ and $S_1(\lambda(A_t))+S_3(\lambda(A_t))=t-3>0$. Thus the quadratic solution $u(x)=\frac12 x^\T Q_t x$ of \eqref{eq:main-pde} fails \eqref{eq:2-psh} and satisfies \eqref{eq:s1-s3} strictly. Along any negative eigendirection of $Q_t$, $u$ tends to $-\infty$, and hence it also fails the positive quadratic lower bound used in the growth results recalled above.

Geometrically, condition \eqref{eq:s1-s3} means that
\begin{equation*}
  2u_{ee}+u_{ff}+u_{gg}\ge0 \quad\text{in }\R^n
\end{equation*}
for every orthonormal triple $e,f,g\in\R^n$, where the left-hand side is the sum of the traces of $D^2u$ on the $2$-planes $\operatorname{span}\{e,f\}$ and $\operatorname{span}\{e,g\}$. The general weighted trace formula for pairs of $p$-planes will be proved in Remark~\ref{rem:weighted-traces}.
\end{remark}

To measure the negative curvature of $u\in C^2(\R^n)$, put
\begin{equation}\label{eq:b-B-def}
  b(x):=\left(-\lambda_n(D^2u(x))\right)_+,\quad
  B=B(u):=\sup_{x\in\R^n}b(x)\in[0,\infty],
\end{equation}
where $t_+:=\max\{t,0\}$. Here $B=0$ means that $u$ is convex and $B<\infty$ means that $u$ is semiconvex on $\R^n$. Following Harvey and Lawson \cite{HL13,HL14}, for a real number $1<s\le n$, set $r:=\lceil s\rceil\in\{2,\ldots,n\}$ and for ordered vectors $\mu_1\ge\cdots\ge\mu_n$ define
\begin{equation}\label{eq:Ss-def}
  S_s(\mu):=\sum_{i=n-r+2}^n\mu_i+(1+s-r)\mu_{n-r+1}.
\end{equation}
When $s=p$ is an integer, $S_s(\mu)$ coincides with $S_p(\mu)$. A function $u\in C^2(\R^n)$ is called \emph{$s$-plurisubharmonic} if $S_s(\lambda(D^2u))\ge0$ in $\R^n$. For ordered eigenvalues, $S_{s_1}(\lambda(D^2u))\ge0$ implies that $S_{s_2}(\lambda(D^2u))\ge0$ whenever $1<s_1<s_2\le n$.

\begin{theorem}\label{thm:psh-phase}
Let $2\le k\le n-1$ and $1<s\le n$.
\begin{enumerate}[label=\textup{(\roman*)}]
  \item If $1<s<n/k$, then every $u\in C^2(\R^n)$ satisfying $\sigma_k(\lambda(D^2u))=1$ and $S_s(\lambda(D^2u))\ge0$ in $\R^n$ satisfies
  \begin{equation}\label{eq:Bs-sharp}
    B\le B_{n,k,s}:=(s-1)\left[\frac{n}{(n-ks)\binom{n}{k}}\right]^{1/k},
  \end{equation}
  and equality is attained by a quadratic solution of \eqref{eq:main-pde}.
  \item If $s=n/k$, then every $u\in C^2(\R^n)$ satisfying $\sigma_k(\lambda(D^2u))=1$ and $S_{n/k}(\lambda(D^2u))\ge0$ in $\R^n$ satisfies $B<\infty$.
  \item If $n/k\le s\le n$, then for every $R>0$ there exists a quadratic solution of \eqref{eq:main-pde} satisfying $S_s(\lambda(D^2u))>0$ in $\R^n$ with $B>R$.
\end{enumerate}
\end{theorem}

Taking $s=2$ in Theorem~\ref{thm:psh-phase}, we obtain the following semiconvexity dichotomy when $2\le k\le n/2$.

\begin{corollary}\label{cor:2psh-semiconvex}
Let $2\le k\le n/2$, and let $u\in C^2(\R^n)$ satisfy $\sigma_k(\lambda(D^2u))=1$ in $\R^n$ and \eqref{eq:2-psh}.
\begin{enumerate}[label=\textup{(\roman*)}]
  \item If $n\ge2k+1$, then
  \begin{equation*}
    B\le B_{n,k}:=\left[\binom{n-1}{k}-\binom{n-1}{k-1}\right]^{-1/k},
  \end{equation*}
  with equality for $u(x)=\frac12 B_{n,k}(x_1^2+\cdots+x_{n-1}^2-x_n^2)$.
  \item If $n=2k$, then we have that $B<\infty$ for every individual solution $u$; on the other hand, for every $R>0$ there exists a quadratic solution of \eqref{eq:main-pde} in $\R^{2k}$ satisfying strict inequality in \eqref{eq:2-psh} with $B>R$.
\end{enumerate}
\end{corollary}

\begin{remark}\label{rem:2psh-vs-semiconvex}
Assume that $n\ge5$ and $2\le k\le n/2$. Then entire solutions of \eqref{eq:main-pde} satisfy the following strict inclusions:
\begin{equation*}
  \left\{u:\text{\eqref{eq:2-psh} holds}\right\}
  \subsetneq\left\{u:\text{\eqref{eq:s1-s3} holds}\right\}
  \subsetneq\left\{u:B(u)<\infty\right\}.
\end{equation*}
The first inclusion is strict by Remark~\ref{rem:literature-comparison}, and the second inclusion follows from Corollary~\ref{cor:s1s3-semiconvex}. At $(n,k)=(4,2)$, condition \eqref{eq:2-psh} still implies semiconvexity by Corollary~\ref{cor:2psh-semiconvex}\textup{(ii)}.

To see that the second inclusion is strict, let $k\ge2$ and $n\ge k+2$, and consider the $n\times n$ diagonal matrix $M_T:=\diag(T,\ldots,T,\frac52,-1,-1)$. As $T\to\infty$, we have
\begin{align*}
  \sigma_j\left(\lambda(M_T)\right)&=\binom{n-3}{j}T^j+O(T^{j-1})
  \quad\text{for }1\le j\le n-3,\\
  \sigma_{n-2}\left(\lambda(M_T)\right)&=\frac12 T^{n-3}+O(T^{n-4}).
\end{align*}
For all sufficiently large $T>\frac52$, we have that $\lambda(M_T)\in\G_k$ and $S_1(\lambda(M_T))+S_3(\lambda(M_T))=-\frac12<0$. Normalizing $M_T$ as in \eqref{eq:Ht-def}, we obtain a semiconvex quadratic solution of \eqref{eq:main-pde} that fails both \eqref{eq:2-psh} and \eqref{eq:s1-s3}.

For $k\ge3$ and $n=2k-1$, the same matrix $M_T$ can be used due to $2k-1\ge k+2$. In that dimension, Warren's solution in Proposition~\ref{prop:warren-sharpness}\textup{(i)} satisfies both spectral conditions strictly and has $B=\infty$.

At the codimension-one endpoint $n=k+1$ with $k\ge2$, condition \eqref{eq:2-psh} holds automatically on $\G_k$. Indeed, let $\nu$ be obtained from $\mu\in\G_j$ with $j\ge2$ by deleting the $i$-th entry; ellipticity \cite{CNS85,Garding59} implies that $\sigma_{m-1}(\nu)=\partial_{\mu_i}\sigma_m(\mu)>0$ for $2\le m\le j$, and hence $\nu\in\G_{j-1}$. Deleting the largest $k-1$ entries from $\lambda\in\G_k$, we get that $(\lambda_k,\lambda_{k+1})\in\G_1$, that is, $\lambda_k+\lambda_{k+1}>0$. At $(n,k)=(3,2)$, condition \eqref{eq:2-psh} does not imply semiconvexity, as $u_{\mathrm{W}}$ in Proposition~\ref{prop:warren-sharpness}\textup{(i)} has $B=\infty$.

At the linear endpoint $k=1$, equation \eqref{eq:main-pde} is $\Delta u=1$. For $n\ge3$, every entire solution satisfying \eqref{eq:s1-s3}, and in particular every $2$-plurisubharmonic entire solution, is a quadratic polynomial and satisfies the sharp bound $B\le 1/(n-2)$ by Proposition~\ref{prop:low-order-rigidity}\textup{(i)}. In dimension two, condition \eqref{eq:2-psh} holds automatically for $\Delta u=1$, and the cubic polynomial
\begin{equation*}
  v(x_1,x_2)=\frac14(x_1^2+x_2^2)+x_1^3-3x_1x_2^2
\end{equation*}
satisfies $\Delta v=1$ on $\R^2$ with Hessian eigenvalues $\frac12\pm 6\abs{x}$ and $B(v)=\infty$. Its flat extension $w(x_1,x_2,x_3):=v(x_1,x_2)$ is a nonquadratic entire solution of $\Delta w=1$ on $\R^3$ with $S_3(\lambda(D^2w))=1>0$.
\end{remark}

\begin{remark}\label{rem:riesz-sl-comparison}
For $2\le k\le n-1$, consider the model spectrum $\mu=(1,\ldots,1,1-p)\in\R^n$ with $p\ge1$. Note that
\begin{equation*}
  \sigma_j(\mu)
  =\binom{n-1}{j}+(1-p)\binom{n-1}{j-1}
  =\frac{n-jp}{n}\binom{n}{j},
  \quad 1\le j\le k.
\end{equation*}
Then $\mu\in\overline{\G}_k$ if and only if $p\le n/k$, and we also have that $S_s(\mu)=s-p$ for $1<s\le n$. In the potential theory of Harvey and Lawson \cite[Definition~11.3]{HL14}, the numbers $n/k$ and $s$ are the Riesz characteristics of the orthogonally invariant cone subequations determined by $\overline{\G}_k$ and $\{S_s\ge0\}$, and they coincide at the critical order $s=n/k$.

For $1<s\le n$, we see that
\begin{equation*}
  \left\{\nu\in\R^n:\nu_1\ge\cdots\ge\nu_n,\ S_s(\nu)\ge0\right\}\subseteq\overline{\G}_k
  \quad\Longleftrightarrow\quad s\le\frac{n}{k}.
\end{equation*}
Indeed, when $s\le n/k$, the inclusion is immediate if $\nu_n\ge0$ and follows by applying Lemma~\ref{lem:ps-pinch}\textup{(i)} to $\nu/(-\nu_n)$ if $\nu_n<0$; when $s>n/k$, we can take $p=s$ in $\mu$ above to obtain $S_s(\mu)=0$ and $\sigma_k(\mu)<0$. For $1<s<n$, compare \cite[Theorem~11.4]{HL14}. In particular, when $1<s\le n/k$, every $s$-plurisubharmonic solution $u\in C^2(\R^n)$ of $\sigma_k(\lambda(D^2u))=1$ is $k$-admissible, as $\sigma_k$ vanishes on $\partial\G_k$.
\end{remark}

In Sections~\ref{sec:prelim} and~\ref{sec:critical-semiconvex}, we will prove Theorem~\ref{thm:psh-phase} and treat the case $k=2$. For $1<s<n/k$, the sharp bound \eqref{eq:Bs-sharp} follows from spectral comparison and concavity of $\sigma_k^{1/k}$. At the critical threshold, $D^2u/b$ approaches the orthogonal orbit of $\diag(k/(n-k),\ldots,k/(n-k),-1)$ as $b\to\infty$, both under $S_{n/k}(\lambda(D^2u))\ge0$ and, when $n=2k$ with $k\ge3$, under \eqref{eq:s1-s3}. Using a local shifted Legendre transform, weak Harnack estimates, and Savin's theorem \cite{Savin07}, we derive the scale-invariant $C^{2,\alpha}$ estimate \eqref{eq:scale-inv-est}. If $B=\infty$, the point selection in Proposition~\ref{prop:blowup-exclusion} produces a nonconstant continuous limit $h$ of $(b(x_j+R_j z)/b(x_j)-1)_+$ on $\R^n$; on $\{h>0\}$, the rescaled Hessians converge locally uniformly along a subsequence to a smooth matrix field, and the Codazzi identities force $h$ to blow up at a finite point along a line, contradicting continuity. Thus $B<\infty$, and rigidity for $k=2$ follows from \cite[Theorem~1.1]{SY22}.

For $k\ge3$ and $n\ge2k$, the convex case $B=0$ is covered by \cite[Theorem~1.1]{ZZ26}. Assuming $0<B<\infty$, we show in Section~\ref{sec:third-deriv} that $D^2u$ on $\{b\ge d_0\}$ lies in the compact set \eqref{eq:Kd0-def} for every $0<d_0<B$, and we evaluate the second variation of the Rayleigh quotient, polarizing on the minimal eigenspace when $\lambda_n(D^2u)$ is double. A multiaffine expansion and a $2\times2$ Schur-complement comparison show that the rescaled coefficient matrix \eqref{eq:Jtilde-def} is pointwise positive definite; compactness makes this lower bound uniform on $\{b\ge d_0\}$ and leads to the viscosity inequality \eqref{eq:LFb-grad-bound}. In Section~\ref{sec:blowdown}, following \cite{SY22,ZZ26,QYZZ26}, we apply \eqref{eq:LFb-grad-bound} in the shifted Legendre coordinates, use weak Harnack estimates, and pass to the Legendre conjugate to obtain a blow-down limit of $u$ with globally bounded Hessian. The interior Evans--Krylov estimate shows that this limit is a quadratic polynomial, and Savin's theorem then implies that $D^2u$ is constant.

\Needspace{6\baselineskip}
\section{Preliminaries, spectral bounds, and sharpness}\label{sec:prelim}

Let $\Sym(n)$ denote the space of real $n\times n$ symmetric matrices, equipped with the spectral norm
\begin{equation*}
  \norm{H}:=\max_{1\le i\le n}\abs{\lambda_i(H)}.
\end{equation*}
Write $A\ge M$ and $A>M$ when $A-M$ is positive semidefinite and positive definite, respectively. Let $I_m$ denote the identity matrix of order $m$ and use $\diag$ for diagonal and block-diagonal matrices. For $m\ge1$, set $\one_m:=(1,\ldots,1)^\T\in\R^m$; in a list of coordinates, $c\one_m$ denotes $m$ copies of $c$, and blocks of length zero are omitted.

For $H\in\Sym(n)$, define the smooth polynomial $F(H):=\sigma_k(\lambda(H))$, equal to the sum of all $k\times k$ principal minors of $H$, and let $DF(H)\in\Sym(n)$ denote its gradient determined by
\begin{equation*}
  \tr\left(DF(H)M\right)=\left.\frac{\dd}{\dd t}\right|_{t=0}F(H+tM),\quad M\in\Sym(n).
\end{equation*}

\begin{lemma}\label{lem:implicit-tau-global}
Let $2\le k\le n-1$ and $\tau>0$. For every $H\in\Sym(n)$, there exists a unique $\mathcal{E}_\tau(H)\in\R$ satisfying
\begin{equation}\label{eq:implicit-tau-def}
  \lambda\left(H-\mathcal{E}_\tau(H)I_n\right)\in\G_k,\quad
  \sigma_k\left(\lambda\left(H-\mathcal{E}_\tau(H)I_n\right)\right)=\tau.
\end{equation}
The operator $\mathcal{E}_\tau\in C^\infty(\Sym(n))$ is globally concave and degenerate elliptic on $\Sym(n)$, is uniformly elliptic on $\{H\in\Sym(n):\norm{H}\le M_1\}$ for every $M_1>0$, and satisfies $\mathcal{E}_\tau(H)=0$ if and only if $\lambda(H)\in\G_k$ and $\sigma_k(\lambda(H))=\tau$. For each $M_1>0$, the infimum of supporting affine functions
\begin{equation}\label{eq:Ehat-trunc}
  \widehat{\mathcal{E}}_{\tau,M_1}(M):=\inf_{\norm{H}\le M_1}\left(\mathcal{E}_\tau(H)+\tr\left(D\mathcal{E}_\tau(H)(M-H)\right)\right),\quad M\in\Sym(n),
\end{equation}
is globally concave and globally uniformly elliptic on $\Sym(n)$, satisfies $\widehat{\mathcal{E}}_{\tau,M_1}\ge\mathcal{E}_\tau$ on $\Sym(n)$, and agrees with $\mathcal{E}_\tau$ on $\{H\in\Sym(n):\norm{H}\le M_1\}$.
\end{lemma}

\begin{proof}
In the notation of Zhou and Zhu \cite[Definition~2.1 and~(2.7)--(2.8)]{ZZ26}, we have that $P_{I_n}=F/\binom{n}{k}$, and for $P=F/\tau$ we obtain the operator $E_P=-t_P=\mathcal{E}_\tau$ in \eqref{eq:implicit-tau-def}. Indeed, for each $H\in\Sym(n)$, the set $\{s\in\R:\lambda(H-sI_n)\in\G_k\}$ is an open half-line $(-\infty,r_k(H))$ on which $s\mapsto F(H-sI_n)$ decreases strictly from $\infty$ to $0$ with derivative $-\tr DF(H-sI_n)<0$ \cite{CNS85,Garding59}. Thus \eqref{eq:implicit-tau-def} admits a unique root $s=\mathcal{E}_\tau(H)$, and we have that $\mathcal{E}_\tau(H)=0$ if and only if $\lambda(H)\in\G_k$ and $F(H)=\tau$. By the implicit function theorem applied to $(H,s)\mapsto F(H-sI_n)-\tau$, we see that $\mathcal{E}_\tau\in C^\infty(\Sym(n))$ and
\begin{equation}\label{eq:DEtau-formula}
  D\mathcal{E}_\tau(H)=\frac{DF\left(H-\mathcal{E}_\tau(H)I_n\right)}{\tr DF\left(H-\mathcal{E}_\tau(H)I_n\right)}>0
  \quad\text{for all }H\in\Sym(n).
\end{equation}
For each $M_1>0$, continuity of $\mathcal{E}_\tau$ ensures that $\{H-\mathcal{E}_\tau(H)I_n:\norm{H}\le M_1\}$ is compact in $\{A\in\Sym(n):\lambda(A)\in\G_k\}$, and uniform ellipticity of $\mathcal{E}_\tau$ on $\{H\in\Sym(n):\norm{H}\le M_1\}$ follows from \eqref{eq:DEtau-formula}.

To verify concavity, let $H_0,H_1\in\Sym(n)$ and $t\in[0,1]$, and set $s_i:=\mathcal{E}_\tau(H_i)$ and $M_i:=H_i-s_i I_n$ for $i=0,1$. Then
\begin{equation*}
  M_t:=(1-t)M_0+tM_1=\left((1-t)H_0+tH_1\right)-\left((1-t)s_0+ts_1\right)I_n.
\end{equation*}
By concavity of $M\mapsto\sigma_k(\lambda(M))^{1/k}$ on $\{M\in\Sym(n):\lambda(M)\in\G_k\}$, we have $\lambda(M_t)\in\G_k$ and $\sigma_k(\lambda(M_t))^{1/k}\ge\tau^{1/k}$, which implies that $\mathcal{E}_\tau((1-t)H_0+tH_1)\ge(1-t)s_0+ts_1$. By concavity, each supporting affine function in \eqref{eq:Ehat-trunc} lies above $\mathcal{E}_\tau$ and agrees with it at the point of tangency. Choose $\lambda_0,\Lambda_0>0$ such that $\lambda_0 I_n\le D\mathcal{E}_\tau(H)\le\Lambda_0 I_n$ for all $\norm{H}\le M_1$. Adding $N\ge0$ to $M$ increases each affine function by an amount between $\lambda_0\tr N$ and $\Lambda_0\tr N$. Taking the infimum, we obtain
\begin{equation*}
  \lambda_0\tr N\le\widehat{\mathcal{E}}_{\tau,M_1}(M+N)-\widehat{\mathcal{E}}_{\tau,M_1}(M)\le\Lambda_0\tr N.
\end{equation*}
Thus $\widehat{\mathcal{E}}_{\tau,M_1}$ is globally concave and uniformly elliptic on $\Sym(n)$, and it coincides with $\mathcal{E}_\tau$ on $\{\norm{M}\le M_1\}$.
\end{proof}

\begin{lemma}\label{lem:prelim-reg}
Let $2\le k\le n-1$, and let $u\in C^2(\R^n)$ be an entire solution of \eqref{eq:main-pde}.
\begin{enumerate}[label=\textup{(\roman*)}]
  \item The function $u$ belongs to $C^\infty(\R^n)$.
  \item If either $B=0$ or $\sup_{\R^n}\norm{D^2u}<\infty$, then $u$ is a quadratic polynomial.
\end{enumerate}
\end{lemma}

\begin{proof}
(i) For $r>0$ and $x\in\R^n$, write $B_r(x):=\{y\in\R^n:\abs{y-x}<r\}$ and $B_r:=B_r(0)$. By Lemma~\ref{lem:implicit-tau-global}, $u$ solves $\mathcal{E}_1(D^2u)=0$ in $\R^n$ with $\mathcal{E}_1\in C^\infty(\Sym(n))$ and $D\mathcal{E}_1(D^2u)>0$. On each ball $B_R$, the Hessian $D^2u$ is bounded, which implies that this equation is uniformly elliptic along $u$ on $B_R$. Interior regularity \cite[Lemma~17.16]{GT01} then implies that $u\in C^\infty(\R^n)$.

(ii) Recall $B$ from \eqref{eq:b-B-def}. If $B=0$, then $D^2u\ge0$ in $\R^n$. We know from part~\textup{(i)} that $u\in C^\infty(\R^n)$, and hence $u$ is quadratic by Shankar and Yuan \cite[Theorem~1.1]{SY22} when $k=2$ and by Zhou and Zhu \cite[Theorem~1.1]{ZZ26} when $k\ge3$.

If $\sup_{\R^n}\norm{D^2u}\le M_0<\infty$, then for every $R\ge1$ the rescaled function
\begin{equation*}
  u_R(z):=R^{-2}\left(u(Rz)-u(0)-R\,Du(0)\cdot z\right),\quad z\in B_2,
\end{equation*}
satisfies $\widehat{\mathcal{E}}_{1,M_0}(D^2u_R)=0$ in $B_2$ with $\norm{u_R}_{L^\infty(B_2)}\le 2M_0$. Note that $\widehat{\mathcal{E}}_{1,M_0}(0)=\mathcal{E}_1(0)=-\binom{n}{k}^{-1/k}$ is independent of $R$. By the interior Evans--Krylov estimate \cite{Evans82,Krylov82} in the viscosity form of \cite[Theorem~6.6]{CC95}, there exist constants $\alpha\in(0,1)$ and $C_*>0$ independent of $R$ such that $[D^2u_R]_{C^\alpha(B_1)}\le C_*$. Rescaling back to $u$, we obtain
\begin{equation*}
  [D^2u]_{C^\alpha(B_R)}=R^{-\alpha}[D^2u_R]_{C^\alpha(B_1)}\le C_*R^{-\alpha}\to0
  \quad\text{as }R\to\infty.
\end{equation*}
It follows that $D^2u$ is constant on $\R^n$.
\end{proof}

For $\mu=(\mu_1,\ldots,\mu_N)\in\R^N$, we use the same symbol $\sigma_j(\mu)$ for the $j$-th elementary symmetric polynomial in $N$ variables, with $\sigma_0(\mu):=1$ and $\sigma_j(\mu):=0$ for $j<0$ or $j>N$. We take $\binom{m}{j}:=0$ for integers $m\ge0$ and $j\notin\{0,\ldots,m\}$, and adopt the convention that empty sums vanish. For $1\le j\le m$ and $\tau\in\R$,
\begin{equation}\label{eq:sigma-tau-minus1}
  \sigma_j\left(\tau\one_m,-1\right)
  =\binom{m}{j}\tau^j-\binom{m}{j-1}\tau^{j-1}
  =\binom{m}{j}\tau^{j-1}\left(\tau-\frac{j}{m+1-j}\right).
\end{equation}

Note that if $\nu\in\R^n$ satisfies $\sigma_j(\nu)\ge0$ for $1\le j\le k$, then
\begin{equation*}
  \sigma_m\left(\nu+\eps\one_n\right)=\sum_{j=0}^m\binom{n-j}{m-j}\eps^{m-j}\sigma_j(\nu)>0
\end{equation*}
for every $\eps>0$ and $1\le m\le k$, which implies that $\overline{\G}_k=\{\nu\in\R^n:\sigma_j(\nu)\ge0\text{ for }1\le j\le k\}$. In particular, $[0,\infty)^n\subset\overline{\G}_k$, and as $\overline{\G}_k$ is a convex cone \cite{CNS85,Garding59}, we have that $\overline{\G}_k+[0,\infty)^n\subset\overline{\G}_k$. By Maclaurin's inequality on $\G_k$ extended by continuity to $\overline{\G}_k$, any $\nu\in\overline{\G}_k$ with $\sigma_k(\nu)>0$ belongs to $\G_k$.

Let $2\le k\le n-1$ and $1<s\le n/k$. For a solution $u\in C^2(\R^n)$ of $\sigma_k(\lambda(D^2u))=1$ with $S_s(\lambda(D^2u))\ge0$, set $\mu:=\lambda(D^2u)/b$ wherever $b>0$. Then $\mu_n=-1$, $S_s(\mu)\ge0$, and $\sigma_k(\mu)=b^{-k}$. In the next lemma, we show that $\mu\in\overline{\G}_k$, bound $b$ for $1<s<n/k$, and identify the limiting spectrum as $b\to\infty$ when $s=n/k$.

\begin{lemma}\label{lem:ps-pinch}
Let $2\le k\le n-1$ and $1<s\le n/k$, and put $c_s:=(s-1)^{-1}$.
\begin{enumerate}[label=\textup{(\roman*)}]
  \item Every $\mu=(\mu_1,\ldots,\mu_n)\in\R^n$ satisfying $\mu_1\ge\cdots\ge\mu_n=-1$ and $S_s(\mu)\ge0$ belongs to $\overline{\G}_k$ and satisfies
  \begin{equation}\label{eq:ps-lower}
    \sigma_k(\mu)^{1/k}\ge\left[\binom{n}{k}c_s^k\left(1-\frac{ks}{n}\right)\right]^{1/k}.
  \end{equation}
  \item Assume that $s=n/k$ and put $a_*:=c_s=k/(n-k)$. If $\{\mu^{(\ell)}\}_{\ell=1}^\infty\subset\R^n$ is a sequence of ordered vectors with $\mu_n^{(\ell)}=-1$, $S_{n/k}(\mu^{(\ell)})\ge0$, and $\sigma_k(\mu^{(\ell)})\to0$ as $\ell\to\infty$, then $\mu^{(\ell)}\to(a_*\one_{n-1},-1)$.
\end{enumerate}
\end{lemma}

\begin{proof}
(i) Set $r:=\lceil s\rceil\in\{2,\ldots,n\}$ and $\tau:=\mu_{n-r+1}$. Note that $\mu_n=-1$ and $\mu_i\le\tau$ for $n-r+2\le i\le n-1$. From \eqref{eq:Ss-def}, we have
\begin{equation*}
  0\le S_s(\mu)=-1+\sum_{i=n-r+2}^{n-1}\mu_i+(1+s-r)\tau\le -1+(s-1)\tau,
\end{equation*}
which implies that $\tau\ge c_s$ and
\begin{equation}\label{eq:deficit-sum}
  \sum_{i=n-r+2}^{n-1}(\tau-\mu_i)\le(s-1)\tau-1,
\end{equation}
with $\tau-\mu_i\ge0$ for each $n-r+2\le i\le n-1$.

For any $t\ge c_s$, define the vectors in $\R^n$
\begin{equation*}
  v(t):=\left(t\one_{n-2},\,1-(s-2)t,\,-1\right),\quad
  w:=\left(\one_{n-2},\,2-s,\,0\right),
\end{equation*}
satisfying $v(t)=v(c_s)+(t-c_s)w$. From $\mu_1\ge\cdots\ge\mu_{n-r+1}=\tau$ and \eqref{eq:deficit-sum}, we see that $\sum_{i=1}^{n-1}(\tau-\mu_i)_+\le(s-1)\tau-1$. We can therefore choose $\widehat{\delta}_i\ge(\tau-\mu_i)_+$ for $1\le i\le n-1$ and set
\begin{equation*}
  \widehat{\mu}:=(\tau-\widehat{\delta}_1,\ldots,\tau-\widehat{\delta}_{n-1},-1),\quad
  \sum_{i=1}^{n-1}\widehat{\delta}_i=(s-1)\tau-1.
\end{equation*}
Then $\mu\ge\widehat{\mu}$ coordinatewise. The vector $\widehat{\mu}$ can be written as a convex combination of the $n-1$ vectors obtained by permuting the first $n-1$ coordinates of $v(\tau)$: when $(s-1)\tau-1=0$, we have that $\widehat{\delta}_i=0$ for all $i$ and $\widehat{\mu}=v(\tau)$, and when $(s-1)\tau-1>0$, the convex weights are $\widehat{\delta}_i/((s-1)\tau-1)$.

We will next check that $v(c_s)\in\overline{\G}_k$ and $w\in\G_k$. Note that $1-(s-2)c_s=c_s$, which implies that $v(c_s)=(c_s\one_{n-1},-1)$. By \eqref{eq:sigma-tau-minus1} with $m=n-1$, we see that for $1\le j\le k$,
\begin{equation}\label{eq:vcs-sigma}
  \sigma_j\left(v(c_s)\right)
  =\binom{n-1}{j}c_s^{j-1}\left(c_s-\frac{j}{n-j}\right)
  =\binom{n}{j}c_s^j\left(1-\frac{js}{n}\right)\ge0,
\end{equation}
due to $js\le ks\le n$. For $w$, we have $s\le n/k\le n/2<n$, and hence $\sigma_1(w)=n-s>0$. For $2\le j\le k$, using $s\le n/k\le n/j$, we compute
\begin{equation*}
  \sigma_j(w)=\binom{n-2}{j}+(2-s)\binom{n-2}{j-1}
  =\binom{n-2}{j-1}\left(\frac{n-1}{j}+1-s\right)
  \ge\binom{n-2}{j-1}\left(1-\frac{1}{j}\right)>0.
\end{equation*}
This shows that $w\in\G_k$. Recall that $\overline{\G}_k$ is a permutation-invariant convex cone. It follows that $v(t)=v(c_s)+(t-c_s)w\in\overline{\G}_k$ for all $t\ge c_s$ and $\widehat{\mu}\in\overline{\G}_k$. From $\mu\ge\widehat{\mu}$ coordinatewise and $\overline{\G}_k+[0,\infty)^n\subset\overline{\G}_k$, it follows that $\mu\in\overline{\G}_k$.

By permutation invariance, concavity, $1$-homogeneity, and coordinatewise monotonicity of $\sigma_k^{1/k}$ on $\overline{\G}_k$ \cite{CNS85,Garding59}, we obtain
\begin{equation}\label{eq:ps-squeeze}
  \sigma_k(\mu)^{1/k}\ge\sigma_k(\widehat{\mu})^{1/k}\ge\sigma_k\left(v(\tau)\right)^{1/k}
  \ge\sigma_k\left(v(c_s)\right)^{1/k}+(\tau-c_s)\sigma_k(w)^{1/k}.
\end{equation}
Dropping $(\tau-c_s)\sigma_k(w)^{1/k}\ge0$ and substituting \eqref{eq:vcs-sigma} at $j=k$, we get \eqref{eq:ps-lower}.

(ii) By part~\textup{(i)}, we have that $\mu^{(\ell)}\in\overline{\G}_k$ for each $\ell$. When $s=n/k$, we have $c_s=a_*$ and $\sigma_k(v(a_*))=0$ by \eqref{eq:vcs-sigma}. Along $\{\mu^{(\ell)}\}$, let $\tau_\ell:=\mu_{n-r+1}^{(\ell)}\ge a_*$ and let $\widehat{\mu}^{(\ell)}\in\overline{\G}_k$ be the lower comparison vector constructed in part~\textup{(i)}. Note that $\sigma_k(w)>0$ and $\sigma_k(\mu^{(\ell)})\to0$. Then \eqref{eq:ps-squeeze} implies that $\tau_\ell\to a_*$, and hence $(s-1)\tau_\ell-1\to0$ and $\widehat{\mu}^{(\ell)}\to(a_*\one_{n-1},-1)$.

We also know that $\mu^{(\ell)}\ge\widehat{\mu}^{(\ell)}$ coordinatewise on $\overline{\G}_k$ and that $\sigma_k$ is affine in the first coordinate. By coordinatewise monotonicity of $\sigma_k$ on $\overline{\G}_k$, we obtain
\begin{equation*}
  \sigma_k\left(\mu^{(\ell)}\right)
  \ge\sigma_k\left(\mu_1^{(\ell)},\widehat{\mu}_2^{(\ell)},\ldots,\widehat{\mu}_n^{(\ell)}\right)
  =\sigma_k\left(\widehat{\mu}^{(\ell)}\right)
  +\left(\mu_1^{(\ell)}-\widehat{\mu}_1^{(\ell)}\right)\sigma_{k-1}\left(\widehat{\mu}_2^{(\ell)},\ldots,\widehat{\mu}_n^{(\ell)}\right).
\end{equation*}
By \eqref{eq:sigma-tau-minus1}, we have that $\sigma_{k-1}(\widehat{\mu}_2^{(\ell)},\ldots,\widehat{\mu}_n^{(\ell)})\to\sigma_{k-1}(a_*\one_{n-2},-1)=\frac{1}{n-k}\binom{n-2}{k-1}a_*^{k-2}>0$. From $\sigma_k(\mu^{(\ell)})\to0$ and $\sigma_k(\widehat{\mu}^{(\ell)})\ge0$, it follows that $\mu_1^{(\ell)}-\widehat{\mu}_1^{(\ell)}\to0$. Since $\mu_1^{(\ell)}\ge\mu_i^{(\ell)}\ge\widehat{\mu}_i^{(\ell)}\to a_*$ for $1\le i\le n-1$, we conclude that $\mu^{(\ell)}\to(a_*\one_{n-1},-1)$.
\end{proof}

We now consider \eqref{eq:s1-s3}. For $n=2k$ with $k\ge3$, we obtain the same limiting spectrum as in Lemma~\ref{lem:ps-pinch}\textup{(ii)}.

\begin{lemma}\label{lem:s1s3-pinch}
Let $n\ge5$ and $2\le k\le n/2$.
\begin{enumerate}[label=\textup{(\roman*)}]
  \item For every integer $m\ge1$, every integer $N\ge2$ satisfying $N+2-m\ge\max\{m,3\}$, and every $s\in[0,2]$, we have
  \begin{equation}\label{eq:GNm-lower}
    \sigma_m\left((1+s)\one_N,\,1-s,\,-1\right)
    \ge\left[\binom{N+1}{m}-\binom{N+1}{m-1}\right]+\binom{N}{m-2}s.
  \end{equation}
  In particular, every $\mu=(\mu_1,\ldots,\mu_n)\in\R^n$ satisfying $\mu_1\ge\cdots\ge\mu_{n-1}\ge\mu_n=-1$ and $\mu_{n-2}+\mu_{n-1}\ge2$ belongs to $\overline{\G}_k$ and satisfies $\mu_i\ge c:=1+s$ for $1\le i\le n-2$, where $s:=\max\{0,1-\mu_{n-1}\}\in[0,2]$, as well as
  \begin{equation}\label{eq:s1s3-lower}
    \sigma_k(\mu)\ge\left[\binom{n-1}{k}-\binom{n-1}{k-1}\right]
    +\binom{n-2}{k-2}\left(s+\frac{\mu_1-c}{n-k}\right).
  \end{equation}
  \item Let $u\in C^2(\R^n)$ satisfy $\sigma_k(\lambda(D^2u))=1$ in $\R^n$ and \eqref{eq:s1-s3}. Then $u$ is $k$-admissible, and hence solves \eqref{eq:main-pde}. If $n\ge2k+1$, then $B\le B_{n,k}$, where $B_{n,k}$ is defined in Corollary~\ref{cor:2psh-semiconvex}\textup{(i)}. If $n=2k$ and $\{x_\ell\}_{\ell=1}^\infty\subset\{b>0\}$ satisfies $b(x_\ell)\to\infty$, then $\lambda(D^2u(x_\ell))/b(x_\ell)\to(\one_{2k-1},-1)$.
\end{enumerate}
\end{lemma}

\begin{proof}
(i) Put $c:=1+s$ and $\tilde{d}:=N+2-m\ge\max\{m,3\}$, and set $\mathcal{G}_{N,m}(s):=\sigma_m(c\one_N,1-s,-1)$. When $m=1$, we have $\mathcal{G}_{N,1}(s)=N+(N-1)s\ge N=\binom{N+1}{1}-\binom{N+1}{0}$.

Assume now that $m\ge2$, and set $A:=\frac{\tilde{d}-1}{m}-\frac{m-1}{\tilde{d}}=\frac{(\tilde{d}-m)(N+1)}{m\tilde{d}}\ge0$, where
\begin{equation*}
  \binom{N}{m-1}A=\binom{N+1}{m}-\binom{N+1}{m-1},\quad
  \binom{N}{m-1}\frac{m-1}{\tilde{d}}=\binom{N}{m-2}.
\end{equation*}
Expanding $\mathcal{G}_{N,m}(s)=\sigma_m(c\one_N,-1)+(1-s)\sigma_{m-1}(c\one_N,-1)$ via \eqref{eq:sigma-tau-minus1} and $c=1+s$, we obtain
\begin{equation*}
  \frac{\mathcal{G}_{N,m}(s)}{\binom{N}{m-1}c^{m-2}}
  =A+\left(\frac{2(\tilde{d}-1)}{m}-1+\frac{m-1}{\tilde{d}}\right)s
  +\left(\frac{\tilde{d}-1}{m}-1\right)s^2.
\end{equation*}
If $\tilde{d}\ge m+1$, which holds in particular when $m=2$, then $A\ge0$, $\frac{\tilde{d}-1}{m}-1\ge0$, and $\frac{2(\tilde{d}-1)}{m}-1\ge1>0$. In this case the right-hand side is at least $A+\frac{m-1}{\tilde{d}}s$, and multiplying by $\binom{N}{m-1}c^{m-2}\ge\binom{N}{m-1}$, we get \eqref{eq:GNm-lower}.

If $\tilde{d}=m\ge3$, then $A=0$ and the quotient above simplifies to $\frac{(2m-3-s)s}{m}$. For $m\ge4$, we have $2m-3-s\ge m-1$ on $[0,2]$. For $m=3$, we compute
\begin{equation*}
  c^{m-2}(3-s)=(1+s)(3-s)=4-(s-1)^2\ge3>2,
\end{equation*}
and it follows that \eqref{eq:GNm-lower} holds for all stated values of $m$.

Now let $\mu\in\R^n$ satisfy $\mu_1\ge\cdots\ge\mu_n=-1$ and $\mu_{n-2}+\mu_{n-1}\ge2$. When $\mu_{n-1}\ge1$, we have $s=0$ and $c=1$; when $-1\le\mu_{n-1}<1$, we have $s=1-\mu_{n-1}$ and $c=2-\mu_{n-1}$. In both cases, $\mu_i\ge c$ for $1\le i\le n-2$ and
\begin{equation*}
  \mu\ge\left(\mu_1,c\one_{n-3},1-s,-1\right)\ge v_*(s):=\left(c\one_{n-2},1-s,-1\right)
\end{equation*}
coordinatewise. Applying \eqref{eq:GNm-lower} with $N=n-2$ and $1\le m\le k$, where $N+2-m=n-m\ge n-k\ge\max\{k,3\}$ and the right-hand side is nonnegative due to $m\le k\le n/2$, we see that $v_*(s)\in\overline{\G}_k$, and hence $\mu\in\overline{\G}_k$ by $\overline{\G}_k+[0,\infty)^n\subset\overline{\G}_k$. Adding $\eps\one_n$ to each vector, using $\nabla\sigma_k>0$ on $\G_k$ \cite{CNS85,Garding59}, and sending $\eps\downarrow0$, we obtain
\begin{equation*}
  \sigma_k(\mu)\ge\sigma_k\left(\mu_1,c\one_{n-3},1-s,-1\right)
  =\mathcal{G}_{n-2,k}(s)+(\mu_1-c)\,\mathcal{G}_{n-3,k-1}(s).
\end{equation*}
By \eqref{eq:GNm-lower} at $(N,m)=(n-3,k-1)$, where $N=n-3\ge2$ and $N+2-m=n-k\ge\max\{k-1,3\}$, we have
\begin{equation*}
  \mathcal{G}_{n-3,k-1}(s)\ge\binom{n-2}{k-1}-\binom{n-2}{k-2}
  =\frac{n-2k+1}{k-1}\binom{n-2}{k-2}\ge\frac{1}{n-k}\binom{n-2}{k-2},
\end{equation*}
where we used that $n-2k+1\ge1$ and $k-1<n-k$ due to $n\ge2k$. Substituting this bound and \eqref{eq:GNm-lower} for $(N,m)=(n-2,k)$ into the expansion above, we obtain \eqref{eq:s1s3-lower}.

(ii) When $b(x)=0$, we have that $\lambda(D^2u(x))\in[0,\infty)^n\subset\overline{\G}_k$. At any $x\in\{b>0\}$, we can apply part~\textup{(i)} to $\mu=\lambda(D^2u(x))/b(x)$, which satisfies $\sigma_k(\mu)=b(x)^{-k}$, to obtain that $\mu\in\overline{\G}_k$ and hence $\lambda(D^2u(x))=b(x)\mu\in\overline{\G}_k$. As $\sigma_k(\lambda(D^2u(x)))=1>0$ for all $x\in\R^n$, it follows that $\lambda(D^2u)\in\G_k$ on $\R^n$, that is, $u$ solves \eqref{eq:main-pde}.

When $n\ge2k+1$, dropping the second term in \eqref{eq:s1s3-lower} shows that $b(x)^{-k}\ge B_{n,k}^{-k}>0$ on $\{b>0\}$, and thus $B\le B_{n,k}$.

When $n=2k$, the first bracket in \eqref{eq:s1s3-lower} vanishes. Along any sequence $\{x_\ell\}\subset\{b>0\}$ with $b(x_\ell)\to\infty$, put $\mu^{(\ell)}:=\lambda(D^2u(x_\ell))/b(x_\ell)$, $s_\ell:=\max\{0,1-\mu_{2k-1}^{(\ell)}\}$, and $c_\ell:=1+s_\ell$. By \eqref{eq:s1s3-lower}, we have
\begin{equation*}
  b(x_\ell)^{-k}\ge\binom{2k-2}{k-2}\left(s_\ell+\frac{\mu_1^{(\ell)}-c_\ell}{k}\right)\ge0,
\end{equation*}
which forces $s_\ell\to0$, $c_\ell\to1$, and $\mu_1^{(\ell)}\to1$. Note that $\mu_{2k-1}^{(\ell)}\ge 1-s_\ell$ and $\mu_1^{(\ell)}\ge\mu_i^{(\ell)}\ge\mu_{2k-1}^{(\ell)}$ for $1\le i\le 2k-1$. It follows that $\mu^{(\ell)}\to(\one_{2k-1},-1)$.
\end{proof}

\Needspace{5\baselineskip}
\begin{remark}\label{rem:42-obstruction}
The pointwise estimate \eqref{eq:s1s3-lower} does not extend to $(n,k)=(4,2)$. Indeed, for $\mu_t=(t,t,-1,-1)$ with $t>2+\sqrt{3}$, we have $\sigma_1(\mu_t)=2t-2>0$, $S_1(\mu_t)+S_3(\mu_t)=t-3>0$, and
\begin{equation*}
  0<\sigma_2(\mu_t)=t^2-4t+1\to0 \quad\text{as }t\downarrow 2+\sqrt{3},
\end{equation*}
but the right-hand side of \eqref{eq:s1s3-lower}, evaluated at $s=2$ and $c=3$, is equal to $\frac12(t+1)$ and tends to $\frac12(3+\sqrt{3})>0$. For $Q_t$ in \eqref{eq:Ht-def}, as $t\downarrow 2+\sqrt{3}$ we have
\begin{equation*}
  -\lambda_4(Q_t)=\sigma_2(\mu_t)^{-1/2}\to\infty,\quad
  \frac{\lambda(Q_t)}{-\lambda_4(Q_t)}=\mu_t\to(2+\sqrt{3},2+\sqrt{3},-1,-1).
\end{equation*}

For $2\le k\le n-1$, we have that
\begin{equation*}
  \left\{\nu\in\R^n:\nu_1\ge\cdots\ge\nu_n,\ S_1(\nu)+S_3(\nu)\ge0\right\}\subseteq\overline{\G}_k
  \quad\Longleftrightarrow\quad n\ge5\text{ and }2\le k\le\frac{n}{2}.
\end{equation*}
When $\nu_n\ge0$, we have that $\nu\in[0,\infty)^n\subset\overline{\G}_k$; when $\nu_n<0$, sufficiency follows by applying Lemma~\ref{lem:s1s3-pinch}\textup{(i)} to $\nu/(-\nu_n)$, and thus $k$-admissibility is automatic under the assumptions of Theorem~\ref{thm:s1-s3-main}. Conversely, when $n<2k$, the ordered vector $\nu=(\one_{n-1},-1)$ satisfies $S_1(\nu)+S_3(\nu)=0$ and $\sigma_k(\nu)<0$ by \eqref{eq:sigma-tau-minus1}; when $(n,k)=(4,2)$, the vector $\nu=(3,3,-1,-1)$ satisfies $S_1(\nu)+S_3(\nu)=0$ and $\sigma_2(\nu)=-2<0$.

On the other hand, at $(n,k)=(4,2)$, any ordered $\nu\in\R^4$ with $\sigma_2(\nu)=1$ and $S_1(\nu)+S_3(\nu)\ge0$ still belongs to $\G_2$. Indeed, we have that
\begin{equation*}
  \sigma_1(\nu)=S_1(\nu)+S_3(\nu)+\nu_1-\nu_4\ge0,\quad
  \sigma_1(\nu)^2=\sum_{i=1}^4\nu_i^2+2\sigma_2(\nu)\ge2,
\end{equation*}
and it follows that $\sigma_1(\nu)>0$.
\end{remark}

To verify the sharpness statements in Remark~\ref{rem:sharpness}, we recall Warren's example \cite[Theorem~1]{Warren16}. For $(y,t)\in\R^{2k-2}\times\R$, define
\begin{equation}\label{eq:warren-sol}
  u_{\mathrm{W}}(y,t):=\frac12\e^t\abs{y}^2+\binom{2k-2}{k-1}^{-1}(k-1)^{-2}\e^{-(k-1)t}-\frac{k-1}{k}\e^t,
\end{equation}
and for each integer $r\ge1$ define $u_{\mathrm{W},r}(y,t,z):=u_{\mathrm{W}}(y,t)$ for $(y,t,z)\in\R^{2k-2}\times\R\times\R^r=\R^{2k-1+r}$.

\begin{proposition}\label{prop:warren-sharpness}
Let $k\ge2$.
\begin{enumerate}[label=\textup{(\roman*)}]
  \item On $\R^{2k-1}$, the function $u_{\mathrm{W}}$ in \eqref{eq:warren-sol} is a real-analytic nonpolynomial entire solution of \eqref{eq:main-pde} satisfying $B=\infty$ and $\lambda_{2k-2}(D^2u_{\mathrm{W}})+\lambda_{2k-1}(D^2u_{\mathrm{W}})>0$ everywhere on $\R^{2k-1}$.
  \item For every integer $r\ge1$, the function $u_{\mathrm{W},r}$ is a real-analytic nonpolynomial entire solution of \eqref{eq:main-pde} on $\R^{2k-1+r}$ with $B=\infty$ satisfying $S_p(\lambda(D^2u_{\mathrm{W},r}))>0$ everywhere on $\R^{2k-1+r}$ for all $r+2\le p\le 2k-1+r$. In particular, when $r=1$ and $n=2k$, $u_{\mathrm{W},1}$ satisfies $S_p(\lambda(D^2u_{\mathrm{W},1}))>0$ for all $3\le p\le 2k$ and $S_{p-1}(\lambda(D^2u_{\mathrm{W},1}))+S_{p+1}(\lambda(D^2u_{\mathrm{W},1}))>0$ for all $3\le p\le 2k-1$ everywhere on $\R^{2k}$.
\end{enumerate}
\end{proposition}

\begin{proof}
(i) The function $u_{\mathrm{W}}$ is real analytic on $\R^{2k-1}$. Write $u_{\mathrm{W}}(y,t)=\frac12\e^t\abs{y}^2+g(t)$, where
\begin{equation}\label{eq:gpp-def}
  g''(t)=\binom{2k-2}{k-1}^{-1}\e^{-(k-1)t}-\frac{k-1}{k}\e^t.
\end{equation}
Then $D^2_{yy}u_{\mathrm{W}}=\e^t I_{2k-2}$, $D_y\partial_t u_{\mathrm{W}}=\e^t y$, and $\partial_{tt}u_{\mathrm{W}}=\frac12\e^t\abs{y}^2+g''(t)$. Choosing an orthonormal basis $\{\xi_1,\ldots,\xi_{2k-2}\}$ of $\R^{2k-2}$ with $y=\abs{y}\xi_{2k-2}$, we represent $D^2u_{\mathrm{W}}(y,t)$ in block-diagonal form as
\begin{equation*}
  D^2u_{\mathrm{W}}(y,t)=\e^t I_{2k-3}\oplus M_2(y,t),\quad
  M_2(y,t):=\begin{pmatrix}
    \e^t & \e^t\abs{y}\\[3pt]
    \e^t\abs{y} & \frac12\e^t\abs{y}^2+g''(t)
  \end{pmatrix}.
\end{equation*}

Let $\lambda_+(y,t)\ge\lambda_-(y,t)$ denote the eigenvalues of $M_2(y,t)$. By a direct calculation, we have
\begin{align*}
  \tr M_2(y,t)&=\e^t+g''(t)+\frac12\e^t\abs{y}^2,\quad
  \det M_2(y,t)=\e^t g''(t)-\frac12\e^{2t}\abs{y}^2,\\
  \left(\lambda_+(y,t)-\e^t\right)\left(\lambda_-(y,t)-\e^t\right)
  &=\det\left(M_2(y,t)-\e^t I_2\right)=-\e^{2t}\abs{y}^2\le0.
\end{align*}
Hence the ordered eigenvalues of $D^2u_{\mathrm{W}}(y,t)$ are
\begin{equation}\label{eq:warren-eigs}
  \lambda_1=\lambda_+(y,t)\ge\lambda_i=\e^t\ge\lambda_{2k-1}=\lambda_-(y,t),
  \quad 2\le i\le 2k-2.
\end{equation}

In the expansion of $\sigma_k(\lambda(D^2u_{\mathrm{W}}(y,t)))$ via \eqref{eq:warren-eigs}, the $\abs{y}^2$ terms in $\e^{(k-1)t}\tr M_2$ and $\e^{(k-2)t}\det M_2$ cancel due to $\binom{2k-3}{k-1}=\binom{2k-3}{k-2}$. By Pascal's identity and \eqref{eq:gpp-def}, we obtain
\begin{equation*}
  \sigma_k\left(\lambda(D^2u_{\mathrm{W}}(y,t))\right)
  =\binom{2k-2}{k}\e^{kt}+\binom{2k-2}{k-1}\e^{(k-1)t}g''(t)=1.
\end{equation*}
By \eqref{eq:warren-eigs}, the largest $2k-2$ eigenvalues of $D^2u_{\mathrm{W}}(y,t)$ are at least $\e^t>0$; from $\sigma_k(\lambda(D^2u_{\mathrm{W}}))=1$ and \cite[Lemma~4]{Warren16}, it follows that $\lambda(D^2u_{\mathrm{W}})\in\G_k$ on $\R^{2k-1}$.

Next, from \eqref{eq:gpp-def} and \eqref{eq:warren-eigs}, we compute
\begin{align*}
  \left(\lambda_+(y,t)+\e^t\right)\left(\lambda_-(y,t)+\e^t\right)
  &=\det\left(M_2(y,t)+\e^t I_2\right)
  =2\e^t\left(\e^t+g''(t)\right)\\
  &=2\e^t\left(\frac{1}{k}\e^t+\binom{2k-2}{k-1}^{-1}\e^{-(k-1)t}\right)>0.
\end{align*}
Note that $\lambda_+(y,t)+\e^t\ge 2\e^t>0$. Dividing by $\lambda_+(y,t)+\e^t$, we obtain that
\begin{equation}\label{eq:warren-2psh-pos}
  \lambda_{2k-2}\left(D^2u_{\mathrm{W}}(y,t)\right)+\lambda_{2k-1}\left(D^2u_{\mathrm{W}}(y,t)\right)
  =\e^t+\lambda_-(y,t)>0
\end{equation}
everywhere on $\R^{2k-1}$. At $y=0$, we have that $D^2u_{\mathrm{W}}(0,t)=\diag(\e^t I_{2k-2},g''(t))$ with $g''(t)\to-\infty$ as $t\to\infty$, which shows that $B=\infty$; also, $\partial_{y_1 y_1}u_{\mathrm{W}}(0,t)=\e^t$ is not a polynomial in $t$.

(ii) Appending $r\ge1$ flat variables appends $r$ zero eigenvalues to $\lambda(D^2u_{\mathrm{W}})$, and thus $u_{\mathrm{W},r}$ solves \eqref{eq:main-pde}, is nonpolynomial, and satisfies $B=\infty$.

By \eqref{eq:warren-eigs}, the $r+2$ smallest eigenvalues of $D^2u_{\mathrm{W},r}(y,t,z)$ consist of $r$ zeros, $\lambda_-(y,t)$, and $\e^t$, counted with multiplicity, and all other eigenvalues are at least $\e^t>0$. By \eqref{eq:warren-2psh-pos}, it follows that
\begin{equation*}
  S_p\left(\lambda(D^2u_{\mathrm{W},r})\right)
  \ge S_{r+2}\left(\lambda(D^2u_{\mathrm{W},r})\right)
  =\e^t+\lambda_-(y,t)>0,
  \quad r+2\le p\le 2k-1+r.
\end{equation*}
When $r=1$, we also have $S_{p-1}(\mu)+S_{p+1}(\mu)\ge 2S_p(\mu)>0$ for every $3\le p\le 2k-1$ and $\mu=\lambda(D^2u_{\mathrm{W},1})$.
\end{proof}

\Needspace{5\baselineskip}
\begin{remark}\label{rem:weighted-traces}
For $2\le p\le n-1$, let $(V,W)$ range over ordered pairs of $p$-planes in $\R^n$ such that $E=V\cap W$ has dimension $p-1$ and $V\cap E^\perp$ is orthogonal to $W\cap E^\perp$. For $H\in\Sym(n)$ with ordered eigenvalues $\lambda_1\ge\cdots\ge\lambda_n$, write $S_j:=S_j(\lambda(H))$. For each fixed $a\in[0,1]$, we have
\begin{align*}
  S_p&\le\min_{V,W}\left(a\tr(P_V H)+(1-a)\tr(P_W H)\right)\\
  &=S_p+\min\{a,1-a\}(\lambda_{n-p}-\lambda_{n-p+1})
  \le\frac12(S_{p-1}+S_{p+1}).
\end{align*}
By interchanging $V$ and $W$, we can assume that $a\ge\frac12$. Using $P_V+P_W=P_E+P_{V+W}$, we have
\begin{equation*}
  a\tr(P_V H)+(1-a)\tr(P_W H)
  =(2a-1)\tr(P_V H)+(1-a)\left(\tr(P_E H)+\tr(P_{V+W}H)\right).
\end{equation*}
In an ordered orthonormal eigenbasis $e_1,\ldots,e_n$ of $H$, put $E:=\operatorname{span}\{e_{n-p+2},\ldots,e_n\}$, $V:=E\oplus\R e_{n-p+1}$, and $W:=E\oplus\R e_{n-p}$. Note that $\dim V=p$, $\dim E=p-1$, and $\dim(V+W)=p+1$. Then this pair minimizes all three traces on the right simultaneously, and we get that the weighted minimum is equal to $(2a-1)S_p+(1-a)(S_{p-1}+S_{p+1})$. The two inequalities follow from $\lambda_{n-p}\ge\lambda_{n-p+1}$. The upper bound is attained at $a=\frac12$, which shows that equal weights provide the weakest nonnegativity condition.

Fix $k\ge3$ and $a\in[0,1]$. For $p=2$, nonnegativity of the weighted minimum implies \eqref{eq:s1-s3}, and it follows from Theorem~\ref{thm:s1-s3-main} that rigidity holds for $n\ge2k$. In dimension $2k-1$, the same minimum is strictly positive for Warren's nonpolynomial solution $u_{\mathrm{W}}$ in Proposition~\ref{prop:warren-sharpness}\textup{(i)} due to $S_2(\lambda(D^2u_{\mathrm{W}}))>0$, and hence the dimension threshold $2k$ is still sharp. In dimension $2k$, the flat extension $u_{\mathrm{W},1}$ satisfies $S_p(\lambda(D^2u_{\mathrm{W},1}))>0$ for every $3\le p\le 2k-1$ by Proposition~\ref{prop:warren-sharpness}\textup{(ii)}, and it follows from the lower bound that the weighted minimum is strictly positive for each of these orders.
\end{remark}

\section{Automatic semiconvexity at the critical threshold}\label{sec:critical-semiconvex}

In this section, we will establish a general semiconvexity criterion for entire solutions of \eqref{eq:main-pde} such that the normalized Hessian approaches the orthogonal orbit of a critical boundary matrix along sequences where the smallest eigenvalue tends to $-\infty$. This criterion will be applied at $s=n/k$ for $2\le k\le n-1$, and under \eqref{eq:s1-s3} at $n=2k$ for $k\ge3$.

Fix $2\le k\le n-1$. Recall $F(H)=\sigma_k(\lambda(H))$ on $\Sym(n)$ from Section~\ref{sec:prelim} and $a_*=k/(n-k)$ from Lemma~\ref{lem:ps-pinch}\textup{(ii)}, write $DF(H)=(F^{ij}(H))_{i,j=1}^n$, and set $A_*:=\diag(a_* I_{n-1},-1)\in\Sym(n)$. By \eqref{eq:sigma-tau-minus1}, we have $F(A_*)=0$, $\sigma_j(\lambda(A_*))>0$ for $1\le j\le k-1$, and $DF(A_*)>0$ is diagonal with
\begin{equation}\label{eq:DFAstar-pos}
  \begin{aligned}
    F^{ii}(A_*)&=\sigma_{k-1}\left(a_*\one_{n-2},-1\right)=\frac{1}{n-k}\binom{n-2}{k-1}a_*^{k-2}>0,
    \quad 1\le i\le n-1,\\
    F^{nn}(A_*)&=\binom{n-1}{k-1}a_*^{k-1}>0.
  \end{aligned}
\end{equation}

\begin{lemma}\label{lem:implicit-tau}
Let $2\le k\le n-1$. There exist constants $\delta_1,\tau_1,\lambda_*,\Lambda_*,K_*>0$ depending only on $(n,k)$ such that for every $\tau\in(0,\tau_1]$ and every $A\in\Sym(n)$ with $\norm{A-A_*}\le\delta_1$,
\begin{equation}\label{eq:Etau-uniform}
  \lambda_*I_n\le D\mathcal{E}_\tau(A)\le\Lambda_*I_n,\quad
  \norm{D^2\mathcal{E}_\tau(A)}\le K_*.
\end{equation}
\end{lemma}

\begin{proof}
Consider the smooth polynomial map $\Phi(H,s,\tau):=F(H-sI_n)-\tau$ on $\Sym(n)\times\R\times\R$. By \eqref{eq:DFAstar-pos}, at $(A_*,0,0)$ we have
\begin{equation*}
  \Phi(A_*,0,0)=0,\quad
  \partial_s\Phi(A_*,0,0)=-\tr DF(A_*)<0.
\end{equation*}
Note that $\sigma_j(\lambda(A_*))>0$ for $1\le j\le k-1$. By the implicit function theorem, there exist constants $\delta_1,\tau_1>0$ and a smooth map $\mathcal{S}\in C^\infty(\mathcal{U}_*\times(-2\tau_1,2\tau_1))$ on $\mathcal{U}_*:=\{H\in\Sym(n):\norm{H-A_*}<2\delta_1\}$ satisfying
\begin{equation*}
  \mathcal{S}(A_*,0)=0,\quad
  F\left(H-\mathcal{S}(H,\tau)I_n\right)=\tau,\quad
  \sigma_j\left(\lambda\left(H-\mathcal{S}(H,\tau)I_n\right)\right)>0,
  \quad 1\le j\le k-1
\end{equation*}
for all $(H,\tau)\in\mathcal{U}_*\times(-2\tau_1,2\tau_1)$.

Whenever $\tau\in(0,\tau_1]$ and $\norm{H-A_*}\le\delta_1$, we also have that $\sigma_k(\lambda(H-\mathcal{S}(H,\tau)I_n))=\tau>0$. It follows that $\lambda(H-\mathcal{S}(H,\tau)I_n)\in\G_k$, and we get $\mathcal{E}_\tau(H)=\mathcal{S}(H,\tau)$ by uniqueness in Lemma~\ref{lem:implicit-tau-global}. At $(A_*,0)$, we see from \eqref{eq:DFAstar-pos} that
\begin{equation*}
  D_H\mathcal{S}(A_*,0)=\frac{DF(A_*)}{\tr DF(A_*)}>0.
\end{equation*}
Shrinking $\delta_1,\tau_1>0$ if necessary and using the smoothness of $\mathcal{S}$ on $\{H\in\Sym(n):\norm{H-A_*}\le\delta_1\}\times[0,\tau_1]$, we obtain \eqref{eq:Etau-uniform}.
\end{proof}

\begin{lemma}\label{lem:shifted-legendre}
Let $2\le k\le n-1$, let $\Omega$ be either $B_1$ or $\R^n$, and let $v\in C^\infty(\Omega)$ satisfy $\lambda(D^2v)\in\G_k$, $\sigma_k(\lambda(D^2v))=\tau$ in $\Omega$ for some constant $\tau>0$, and $D^2v+\kappa I_n\ge 2I_n$ in $\Omega$ for some constant $\kappa>0$; when $\Omega=B_1$, assume also that $v(0)=0$ and $Dv(0)=0$. Define
\begin{equation*}
  \bar{v}(x):=v(x)+\frac{\kappa}{2}\abs{x}^2,\quad
  L_v:=\sum_{i,j=1}^n F^{ij}\left(D^2v(x)\right)\,\partial_{ij}.
\end{equation*}
\begin{enumerate}[label=\textup{(\roman*)}]
  \item For every $y\in\Omega$, the function $x\mapsto\bar{v}(x)-y\cdot x$ attains a unique minimum in $\Omega$ at a point $x(y)\in\Omega$ satisfying $D\bar{v}(x(y))=y$. The dual potential $w(y):=y\cdot x(y)-\bar{v}(x(y))$ belongs to $C^\infty(\Omega)$ and satisfies $Dw(y)=x(y)\in\Omega$ and
  \begin{equation}\label{eq:unified-w-hess}
    0<D^2w(y)=\left(D^2v(Dw(y))+\kappa I_n\right)^{-1}\le\frac12 I_n
    \quad\text{for all }y\in\Omega.
  \end{equation}
  When $\Omega=B_1$, we have $w(0)=0$ and $Dw(0)=0$; when $\Omega=\R^n$, $D\bar{v}:\R^n\to\R^n$ is a smooth global diffeomorphism and $w(y)=\sup_{x\in\R^n}(x\cdot y-\bar{v}(x))=:\bar{v}^*(y)$.
  \item For every open set $V\subset\Omega$ and $\Psi\in C^2(V)$, the pullback $\psi(x):=\Psi(D\bar{v}(x))$ satisfies, at $x=Dw(y)$ with $y\in V$,
  \begin{equation}\label{eq:unified-dual-push}
    \begin{aligned}
      (L_v\psi)(x)&=\sum_{p,q=1}^n\mathcal{A}_v^{pq}(y)\,\partial_{y_p y_q}\Psi(y),\\
      \mathcal{A}_v(y)&:=\left.\left(D^2v+\kappa I_n\right)\,DF(D^2v)\,\left(D^2v+\kappa I_n\right)\right|_{x=Dw(y)}.
    \end{aligned}
  \end{equation}
  \item Let $\rho,c_0>0$, and let $\{w_j\}_{j=1}^\infty\subset C(\overline{B_\rho})$ be convex functions converging uniformly on $\overline{B_\rho}$ to a convex function $W\in C(\overline{B_\rho})$ satisfying $W(0)=0$ and $W(y)\ge\frac{c_0}{2}\abs{y}^2$ on $\overline{B_\rho}$. Then for every $r\in(0,c_0\rho/4]$, for all sufficiently large $j$ and all $x\in\overline{B_r}$, all maximizers of $y\mapsto x\cdot y-w_j(y)$ and $y\mapsto x\cdot y-W(y)$ on $\overline{B_\rho}$ lie in $B_\rho$, and
  \begin{equation}\label{eq:unified-conj-conv}
    \sup_{\abs{x}\le r}\left\lvert\sup_{y\in\overline{B_\rho}}\left(x\cdot y-w_j(y)\right)-\sup_{y\in\overline{B_\rho}}\left(x\cdot y-W(y)\right)\right\rvert
    \le\sup_{\abs{y}\le\rho}\abs{w_j(y)-W(y)}\to0.
  \end{equation}
\end{enumerate}
\end{lemma}

\begin{proof}
(i) Note that $D^2\bar{v}\ge 2I_n$ on the convex domain $\Omega$. Integrating along segments, we obtain that
\begin{equation*}
  \left(D\bar{v}(x_1)-D\bar{v}(x_2)\right)\cdot(x_1-x_2)\ge 2\abs{x_1-x_2}^2,\quad
  \bar{v}(x)\ge\bar{v}(0)+D\bar{v}(0)\cdot x+\abs{x}^2
\end{equation*}
for all $x,x_1,x_2\in\Omega$. In particular, $D\bar{v}$ is injective on $\Omega$.

When $\Omega=B_1$, we have $\bar{v}(0)=0$ and $D\bar{v}(0)=0$. For each $y\in B_1$, put $r:=\frac12(1+\abs{y})\in(\abs{y},1)$. Then
\begin{equation*}
  \bar{v}(x)-y\cdot x\ge r\left(r-\abs{y}\right)>0=\bar{v}(0)-y\cdot 0
  \quad\text{for all }x\in\partial B_r,
\end{equation*}
and it follows that $x\mapsto\bar{v}(x)-y\cdot x$ attains its minimum on $\overline{B_r}$ at some interior point $x(y)\in B_r\subset B_1$ satisfying $D\bar{v}(x(y))=y$. Due to strong convexity, $x(y)$ is the unique minimizer on $B_1$.

When $\Omega=\R^n$, coercivity $\bar{v}(x)-y\cdot x\to\infty$ as $\abs{x}\to\infty$ ensures a global minimizer $x(y)\in\R^n$ with $D\bar{v}(x(y))=y$. By injectivity of $D\bar{v}$ and the inverse function theorem, $x(y)$ is unique and smooth on $\Omega$. Differentiating $w(y)=y\cdot x(y)-\bar{v}(x(y))$, we get that $Dw(y)=x(y)$ and that \eqref{eq:unified-w-hess} holds.

(ii) For $F-\tau$ with shift $\kappa$, the dual operator on positive definite matrices is $G(N):=\tau-F(N^{-1}-\kappa I_n)$, with gradient
\begin{equation*}
  DG(N)=N^{-1}DF\left(N^{-1}-\kappa I_n\right)N^{-1}.
\end{equation*}
Fix $y\in V$ and let $P_y$ denote the second-order Taylor polynomial of $\Psi$ at $y$. By \eqref{eq:unified-w-hess}, we have that $DG(D^2w(y))=\mathcal{A}_v(y)$. Applying the Legendre--Lewy transformation rule of Shankar and Yuan \cite[Proposition~2.3, (2.17)]{SY20} to the smooth function $\phi:=P_y\circ D\bar{v}$ on $\Omega$, with $\phi\circ Dw=P_y$ on $\Omega$ and vanishing first-order terms due to $L_v(\partial_p\bar{v})=\partial_p F(D^2v)=0$, we see from $D^2\phi(x)=D^2\psi(x)$ at $x=Dw(y)$ and $D^2P_y(y)=D^2\Psi(y)$ that \eqref{eq:unified-dual-push} holds.

(iii) Whenever $\abs{x}\le r\le c_0\rho/4$ and $\abs{y}=\rho$, we have
\begin{equation*}
  \left(W(y)-x\cdot y\right)-\left(W(0)-x\cdot 0\right)
  \ge\frac{c_0}{2}\rho^2-r\rho
  \ge\frac{c_0}{4}\rho^2>0.
\end{equation*}
By uniform convergence $w_j\to W$ on $\overline{B_\rho}$, we have that $(w_j(y)-x\cdot y)-(w_j(0)-x\cdot 0)\ge c_0\rho^2/8>0$ for all $\abs{y}=\rho$ and $\abs{x}\le r$ when $j$ is sufficiently large. Then all maximizers on $\overline{B_\rho}$ lie in $B_\rho$, and taking suprema over $\overline{B_\rho}$, we obtain \eqref{eq:unified-conj-conv}.
\end{proof}

Define the orthogonal orbit of $A_*$ by
\begin{equation}\label{eq:orbit-def}
  \mathcal{O}:=\left\{QA_*Q^\T:Q\in O(n)\right\}\subset\Sym(n),
\end{equation}
where $O(n)$ denotes the orthogonal group of $\R^n$, and set $\dist(M,\mathcal{O}):=\inf_{A\in\mathcal{O}}\norm{M-A}$ for $M\in\Sym(n)$. Whenever $M=Q\diag(\mu_1,\ldots,\mu_n)Q^\T$ with $Q\in O(n)$, we have
\begin{equation}\label{eq:dist-orbit-eig}
  \dist(M,\mathcal{O})\le\norm{M-QA_*Q^\T}
  =\max\left\{\max_{1\le i\le n-1}\abs{\mu_i-a_*},\,\abs{\mu_n+1}\right\}.
\end{equation}

\begin{lemma}\label{lem:near-max-osc}
Let $2\le k\le n-1$. Let $\{v_j\}_{j=1}^\infty\subset C^\infty(B_1)$ satisfy $\lambda(D^2v_j)\in\G_k$ and $\sigma_k(\lambda(D^2v_j))=\tau_j$ in $B_1$ with $\tau_j\to0^+$. Set $b_j:=(-\lambda_n(D^2v_j))_+$, and assume that $b_j(0)=1$, $\sup_{B_1}b_j\le 1+\eps_j$, and
\begin{equation}\label{eq:local-orbit-pinch}
  \sup_{B_1\cap\{b_j\ge 1/2\}}\dist\left(\frac{D^2v_j}{b_j},\,\mathcal{O}\right)\le\eps_j,
\end{equation}
where $\eps_j\to0^+$ as $j\to\infty$. Then there exist constants $r_*\in(0,1/4)$, $\alpha\in(0,1)$, and $C_*>0$ depending only on $(n,k)$ such that
\begin{equation*}
  \lim_{j\to\infty}\sup_{B_{r_*}}\norm{D^2v_j-D^2v_j(0)}=0,\quad
  [D^2v_j]_{C^\alpha(B_{r_*})}\le C_*
\end{equation*}
for all sufficiently large $j$.
\end{lemma}

\begin{proof}
Subtracting $v_j(0)+Dv_j(0)\cdot x$ and rotating coordinates by an orthogonal matrix diagonalizing $D^2v_j(0)$ in nonincreasing order, we can assume that $v_j(0)=0$, $Dv_j(0)=0$, and $D^2v_j(0)\to A_*$ as $j\to\infty$. For all sufficiently large $j$, we have $\sup_{B_1}b_j\le 3/2$ and $D^2v_j+4I_n\ge 2I_n$ in $B_1$.

Applying Lemma~\ref{lem:shifted-legendre}\textup{(i)--(ii)} on $\Omega=B_1$ with $\kappa=4$ and $\tau=\tau_j$, we obtain the dual potential $w_j\in C^\infty(B_1)$ of $\bar{v}_j(x):=v_j(x)+2\abs{x}^2$, satisfying \eqref{eq:unified-dual-push} with $\mathcal{A}_j:=\mathcal{A}_{v_j}$ and $L_j:=L_{v_j}$, as well as
\begin{align*}
  w_j(0)&=0,\quad Dw_j(0)=0,\quad Dw_j(B_1)\subset B_1,\\
  0&<D^2w_j(y)=\left(D^2v_j(Dw_j(y))+4I_n\right)^{-1}\le\frac12 I_n,
  \quad y\in B_1.
\end{align*}

\medskip\noindent\textbf{Step~1.} \textit{Nonnegative supersolution from the partial trace.}
Let $\{e_1,\ldots,e_n\}$ denote the standard basis of $\R^n$, and define
\begin{equation*}
  P:=I_n-e_n e_n^\T,\quad
  T_j(x):=\tr\left(P\,D^2v_j(x)\right)=\sum_{i=1}^{n-1}\partial_{ii}v_j(x).
\end{equation*}
Note that $G(H):=\sigma_k(\lambda(H))^{1/k}$ is concave on $\{H\in\Sym(n):\lambda(H)\in\G_k\}$ and $G(D^2v_j)=\tau_j^{1/k}$ is constant in $B_1$. Differentiating twice in each coordinate direction $e_i$ and multiplying by $k\tau_j^{(k-1)/k}>0$, we see that $L_j(\partial_{ii}v_j)\ge0$. Summing over $1\le i\le n-1$, we get that $L_j T_j\ge0$ in $B_1$.

Let $m:=(n-1)a_*=\tr(PA_*)>0$. Every $A=a_*I_n-(a_*+1)ee^\T\in\mathcal{O}$ with $\abs{e}=1$ satisfies
\begin{equation}\label{eq:P-on-orbit}
  \tr(PA)=(n-1)a_*-(a_*+1)\abs{Pe}^2=m-(a_*+1)\left(1-(e\cdot e_n)^2\right)\le m.
\end{equation}
Note that $\abs{\tr(PM)}\le(n-1)\norm{M}$ for all $M\in\Sym(n)$. From \eqref{eq:local-orbit-pinch} and \eqref{eq:P-on-orbit}, we see that on $B_1\cap\{b_j\ge 1/2\}$,
\begin{equation*}
  T_j(x)\le\left(m+(n-1)\eps_j\right)b_j(x)
  \le M_j:=\left(m+(n-1)\eps_j\right)(1+\eps_j).
\end{equation*}
Then $M_j\to m$ and $T_j(0)\to m$, and for all sufficiently large $j$ we have that $T_j(x)\le\frac58(m+(n-1)\eps_j)<\frac34 m$ whenever $x\in B_1$ satisfies $1/2\le b_j(x)\le 5/8$. Define on $B_1$
\begin{equation*}
  z_j(x):=\begin{cases}
    M_j-\max\left\{T_j(x),\,3m/4\right\}, & x\in B_1\cap\{b_j>1/2\},\\[3pt]
    M_j-3m/4, & x\in B_1\cap\{b_j\le 1/2\}.
  \end{cases}
\end{equation*}
Then $z_j$ equals $M_j-3m/4$ on $B_1\cap\{b_j<5/8\}$, belongs to $C(B_1)$, and satisfies $z_j\ge0$ in $B_1$ with $z_j(0)=M_j-T_j(0)\to0$.

\medskip\noindent\textbf{Step~2.} \textit{Weak Harnack estimate and $C^1$ convergence of $w_j$.}
Put $\widetilde{z}_j(y):=z_j(Dw_j(y))$ for $y\in B_1$. By \eqref{eq:DFAstar-pos}, orthogonal invariance $DF(sQA_*Q^\T)=s^{k-1}Q\,DF(A_*)\,Q^\T$, continuity of $DF$, and \eqref{eq:local-orbit-pinch}, there exist constants $0<\lambda_0\le\Lambda_0<\infty$ depending only on $(n,k)$ such that for all sufficiently large $j$,
\begin{equation*}
  \lambda_0 I_n\le\mathcal{A}_j(y)\le\Lambda_0 I_n
  \quad\text{whenever }y\in B_1\text{ and }b_j\left(Dw_j(y)\right)\ge\frac12.
\end{equation*}

Recall the extremal Pucci operator \cite[Section~2.2]{CC95}
\begin{equation}\label{eq:pucci-def}
  \mathcal{M}^-_{\lambda_0,\Lambda_0}(M):=\inf_{\lambda_0 I_n\le A\le\Lambda_0 I_n}\tr(AM),
  \quad M\in\Sym(n),
\end{equation}
and let $\varphi\in C^2$ touch $\widetilde{z}_j$ from below at $y_0\in B_1$ with $x_0:=Dw_j(y_0)$. If $\widetilde{z}_j(y_0)=M_j-3m/4$, then $\varphi$ attains a local maximum at $y_0$, and it follows that $D^2\varphi(y_0)\le0$. If $\widetilde{z}_j(y_0)<M_j-3m/4$, then $b_j(x_0)>1/2$ and $\widetilde{z}_j=M_j-T_j\circ Dw_j$ is smooth near $y_0$. By \eqref{eq:unified-dual-push}, we obtain
\begin{equation*}
  \mathcal{M}^-_{\lambda_0,\Lambda_0}\left(D^2\varphi(y_0)\right)
  \le\tr\left(\mathcal{A}_j(y_0)D^2\widetilde{z}_j(y_0)\right)
  =-(L_j T_j)(x_0)\le0.
\end{equation*}
Thus $\mathcal{M}^-_{\lambda_0,\Lambda_0}(D^2\widetilde{z}_j)\le0$ in $B_1$ in the viscosity sense. By the Krylov--Safonov weak Harnack inequality \cite[Theorem~4.8]{CC95}, there exist $\theta,C_{\mathrm{WH}}>0$ depending only on $(n,\lambda_0,\Lambda_0)$ such that
\begin{equation*}
  \left(\frac{1}{\abs{B_{1/2}}}\int_{B_{1/2}}\widetilde{z}_j(y)^\theta\dd y\right)^{1/\theta}
  \le C_{\mathrm{WH}}\inf_{B_{1/2}}\widetilde{z}_j\le C_{\mathrm{WH}}\widetilde{z}_j(0)\to0,
\end{equation*}
and it follows that $\widetilde{z}_j\to0$ in measure on $B_{1/2}$.

Note that $M_j-3m/4\to m/4>0$, and hence
\begin{equation*}
  \abs{\left\{y\in B_{1/2}:\widetilde{z}_j(y)=M_j-3m/4\right\}}\to0
  \quad\text{as }j\to\infty.
\end{equation*}
At every $y\in B_{1/2}$ with $\widetilde{z}_j(y)<M_j-3m/4$, we have that $b_j(Dw_j(y))>1/2$, $T_j(Dw_j(y))=M_j-\widetilde{z}_j(y)$, and
\begin{equation*}
  \frac{M_j-\widetilde{z}_j(y)}{m+(n-1)\eps_j}\le b_j\left(Dw_j(y)\right)\le 1+\eps_j.
\end{equation*}
It follows that $b_j\circ Dw_j\to1$ and $T_j\circ Dw_j\to m$ in measure on $B_{1/2}$.

From any subsequence of $j$, extract a further subsequence along which both limits hold almost everywhere on $B_{1/2}$. At each such point $y\in B_{1/2}$, condition \eqref{eq:local-orbit-pinch} ensures that $\{D^2v_j(Dw_j(y))\}$ is bounded and every cluster point $H\in\Sym(n)$ belongs to $\mathcal{O}$ with $\tr(PH)=m$. By \eqref{eq:P-on-orbit}, equality $\tr(PH)=m$ on $\mathcal{O}$ implies that $e=\pm e_n$, and hence $H=A_*$. It follows that $D^2v_j(Dw_j)\to A_*$ in measure on $B_{1/2}$ for the full sequence.

From convergence in measure and the uniform bound $0<D^2w_j\le\frac12 I_n$, it follows that $D^2w_j\to(A_*+4I_n)^{-1}$ in $L^1(B_{1/2};\Sym(n))$. Note that $w_j(0)=0$, $Dw_j(0)=0$, and $0<D^2w_j\le\frac12 I_n$ on $B_1$, which implies that the sequence $\{w_j\}$ is precompact in $C^1(\overline{B_{1/3}})$. Every subsequential limit in $C^1(\overline{B_{1/3}})$ has distributional Hessian $(A_*+4I_n)^{-1}$ and vanishes to first order at the origin, and therefore it is equal to
\begin{equation*}
  W_*(y):=\frac12 y^\T(A_*+4I_n)^{-1}y.
\end{equation*}
By uniqueness of the limit, we get that $w_j\to W_*$ in $C^1(\overline{B_{1/3}})$ for the full sequence.

\medskip\noindent\textbf{Step~3.} \textit{Return to $v_j$ and Savin's small perturbation estimate.}
Note that $A_*+4I_n\le(a_*+4)I_n$. Then we have
\begin{equation*}
  W_*(y)\ge\frac{1}{2(a_*+4)}\abs{y}^2,\quad
  r_0:=\frac{1}{24(a_*+4)}.
\end{equation*}
Apply Lemma~\ref{lem:shifted-legendre}\textup{(iii)} with $\rho=1/3$, $c_0=(a_*+4)^{-1}$, and $r=2r_0=c_0\rho/4$. Whenever $\abs{x}\le 2r_0$, we have $\abs{(A_*+4I_n)x}\le 1/6<1/3$, and for all sufficiently large $j$ the interior maximizers in $B_{1/3}$ satisfy
\begin{equation*}
  \sup_{\abs{y}\le 1/3}\left(x\cdot y-w_j(y)\right)=\bar{v}_j(x),\quad
  \sup_{\abs{y}\le 1/3}\left(x\cdot y-W_*(y)\right)=\frac12 x^\T(A_*+4I_n)x.
\end{equation*}
Subtracting $2\abs{x}^2$, we deduce from \eqref{eq:unified-conj-conv} that
\begin{equation}\label{eq:vj-Linf-conv}
  \sup_{\abs{x}\le 2r_0}\left\lvert v_j(x)-\frac12 x^\T A_*x\right\rvert\to0
  \quad\text{as }j\to\infty.
\end{equation}

Let $\delta_1,\tau_1,\lambda_*,\Lambda_*,K_*>0$ be the constants in Lemma~\ref{lem:implicit-tau}, and set
\begin{equation*}
  A_j:=D^2v_j(0)\to A_*,\quad
  q_j(x):=v_j(x)-\frac12 x^\T A_j x,\quad
  \widetilde{\mathcal{E}}_j(M):=\mathcal{E}_{\tau_j}(A_j+M).
\end{equation*}
For all sufficiently large $j$, we have $\tau_j\in(0,\tau_1]$ and $\norm{A_j-A_*}\le\delta_1/2$. By Lemma~\ref{lem:implicit-tau-global} and Lemma~\ref{lem:implicit-tau}, $\widetilde{\mathcal{E}}_j$ is smooth and globally degenerate elliptic on $\Sym(n)$ with $\widetilde{\mathcal{E}}_j(0)=0$, and satisfies
\begin{equation*}
  \lambda_*I_n\le D\widetilde{\mathcal{E}}_j(M)\le\Lambda_*I_n,\quad
  \norm{D^2\widetilde{\mathcal{E}}_j(M)}\le K_*
  \quad\text{whenever }\norm{M}\le\delta_1/2.
\end{equation*}
Rescaling $\widehat{q}_j(z):=(2r_0)^{-2}q_j(2r_0 z)$ on $B_1$, we have $\widetilde{\mathcal{E}}_j(D^2\widehat{q}_j)=0$ in $B_1$ and $\norm{\widehat{q}_j}_{L^\infty(B_1)}\to0$ by \eqref{eq:vj-Linf-conv} and $A_j\to A_*$.

Set $\delta:=\delta_1/4$. Whenever $\norm{M},\norm{N}\le\delta$ and $N\ge0$, we have $\norm{M+tN}\le\delta_1/2$ for $0\le t\le1$, and hence
\begin{equation*}
  \lambda_*\tr N\le\widetilde{\mathcal{E}}_j(M+N)-\widetilde{\mathcal{E}}_j(M)\le\Lambda_*\tr N.
\end{equation*}
Noting that $\norm{N}\le\tr N\le n\norm{N}$ for $N\ge0$, we see that the operators $\widetilde{\mathcal{E}}_j$ satisfy hypotheses H1, H2, and H4 of \cite{Savin07} with uniform constants independent of $j$. By \cite[Proposition~4.1]{Savin07}, the initial radius in the quadratic approximation iteration can be chosen independently of $j$. Fix such a radius $r\in(0,1/4]$. For the exponent $\alpha\in(0,1)$ in that argument, we have $\norm{\widehat{q}_j}_{L^\infty(B_1)}\le r^{2+\alpha}$ for all sufficiently large $j$, and therefore we can start the iteration at each point of $B_{1/2}$ with the zero polynomial on the ball of radius $r$. Applying \cite[Theorem~1.3]{Savin07} and scaling back, we obtain a constant $C_*>0$ depending only on $(n,k)$ such that
\begin{equation*}
  [D^2v_j]_{C^\alpha(B_{r_0})}=[D^2q_j]_{C^\alpha(B_{r_0})}\le C_*
\end{equation*}
for all sufficiently large $j$. Take $r_*:=r_0/2$. For any unit vector $e\in\R^n$, any $x\in B_{r_*}$, and any $t\in(0,r_*)$, the centered second difference of $q_j$ and the preceding estimate imply that
\begin{equation*}
  \abs{\partial_{ee}q_j(x)}\le 4t^{-2}\norm{q_j}_{L^\infty(B_{r_0})}+C_* t^\alpha.
\end{equation*}
Taking the supremum over $x\in B_{r_*}$ and $\abs{e}=1$, and then sending $j\to\infty$ followed by $t\downarrow0$, we obtain $\sup_{B_{r_*}}\norm{D^2v_j-A_j}\to0$.
\end{proof}

\begin{proposition}\label{prop:blowup-exclusion}
Let $2\le k\le n-1$, and let $u\in C^2(\R^n)$ be an entire solution of \eqref{eq:main-pde}. With $b$ and $B$ defined in \eqref{eq:b-B-def}, suppose that for every sequence $\{x_\ell\}_{\ell=1}^\infty\subset\{b>0\}$ satisfying $b(x_\ell)\to\infty$, one has
\begin{equation}\label{eq:global-orbit-pinch}
  \lim_{\ell\to\infty}\dist\left(\frac{D^2u(x_\ell)}{b(x_\ell)},\,\mathcal{O}\right)=0.
\end{equation}
Then $B<\infty$.
\end{proposition}

\begin{proof}
Suppose for contradiction that $B=\infty$. By Lemma~\ref{lem:prelim-reg}\textup{(i)}, we have that $u\in C^\infty(\R^n)$. By Lemma~\ref{lem:near-max-osc} and \eqref{eq:global-orbit-pinch}, we claim that there exist constants $\theta\in(1,2)$, $\rho\in(0,1/4)$, $\alpha\in(0,1)$, $C_1>0$, and $M_0\ge1$ such that whenever $x\in\R^n$, $R>0$, $M:=b(x)\ge M_0$, and $\sup_{B_R(x)}b\le\theta M$, one has
\begin{equation}\label{eq:scale-inv-est}
  \frac12 M\le b\le\theta M \quad\text{in }B_{\rho R}(x),\quad
  \norm{D^2u}_{L^\infty(B_{\rho R}(x))}+R^\alpha[D^2u]_{C^\alpha(B_{\rho R}(x))}\le C_1 M.
\end{equation}

Indeed, take $\rho:=r_*$ and $\alpha\in(0,1)$ from Lemma~\ref{lem:near-max-osc}. If no such $\theta>1$, $C_1>0$, and $M_0\ge1$ existed, we could find sequences $\theta_j\downarrow1$, $x_j\in\R^n$ with $M_j:=b(x_j)\to\infty$, and $R_j>0$ with $\sup_{B_{R_j}(x_j)}b\le\theta_j M_j$ violating \eqref{eq:scale-inv-est} for $C_1=j$. Rescaling
\begin{equation*}
  v_j(z):=\frac{u(x_j+R_j z)-u(x_j)-R_j\,Du(x_j)\cdot z}{M_j R_j^2},\quad z\in B_1,
\end{equation*}
we see that in $B_1$
\begin{equation*}
  \sigma_k\left(\lambda(D^2v_j)\right)=M_j^{-k}\to0^+,\quad
  b_j(0)=1,\quad
  \sup_{B_1}b_j\le\theta_j\to1.
\end{equation*}
For the orbit $\mathcal{O}$ in \eqref{eq:orbit-def}, condition \eqref{eq:global-orbit-pinch} implies that
\begin{equation*}
  \omega(M):=\sup_{\{b(x)\ge M\}}\dist\left(\frac{D^2u(x)}{b(x)},\,\mathcal{O}\right)\to0
  \quad\text{as }M\to\infty,
\end{equation*}
for otherwise there would exist a sequence with $b(x_\ell)\to\infty$ along which the distance stays bounded away from zero. On $B_1\cap\{b_j\ge 1/2\}$, we have $b(x_j+R_j z)\ge M_j/2$, and thus \eqref{eq:local-orbit-pinch} holds with $\eps_j:=\max\{\theta_j-1,\omega(M_j/2)\}\to0^+$. Applying Lemma~\ref{lem:near-max-osc} to $v_j$ shows that for all sufficiently large $j$,
\begin{equation*}
  b_j\ge\frac12\quad\text{on }B_{r_*},\quad
  \norm{D^2v_j}_{L^\infty(B_{r_*})}+[D^2v_j]_{C^\alpha(B_{r_*})}\le C_2,
\end{equation*}
contradicting the failure of \eqref{eq:scale-inv-est}.

\medskip\noindent\textbf{Step~1.} \textit{Point-selection doubling.}
For each $x\in\{b>0\}$, define
\begin{equation*}
  r(x):=\dist\left(x,\,\{y\in\R^n:b(y)\ge\theta b(x)\}\right).
\end{equation*}
Note that $b$ is continuous and $B=\infty$. Then we have that $0<r(x)<\infty$, and the distance is attained at some point $\widehat{x}\in\R^n$ satisfying $\abs{\widehat{x}-x}=r(x)$ and $b(\widehat{x})=\theta b(x)$.

We claim that for every integer $j\ge1$, there exists $x_j\in\R^n$ with $M_j:=b(x_j)\ge\max\{j,M_0\}$ and $R_j:=r(x_j)>0$ such that
\begin{equation}\label{eq:doubling-preserve}
  r(y)\ge\frac12 R_j
  \quad\text{for all }y\in\overline{B_{jR_j}(x_j)}\text{ with }b(y)\ge M_j.
\end{equation}
To prove \eqref{eq:doubling-preserve}, pick any $x^{(0)}\in\R^n$ with $b(x^{(0)})\ge\max\{j,M_0\}$. If $x^{(m)}$ violates \eqref{eq:doubling-preserve}, choose $x^{(m+1)}\in\R^n$ satisfying
\begin{equation*}
  \abs{x^{(m+1)}-x^{(m)}}\le j\,r(x^{(m)}),\quad
  b(x^{(m+1)})\ge b(x^{(m)}),\quad
  r(x^{(m+1)})<\frac12 r(x^{(m)}).
\end{equation*}
If this iteration never terminated, we would have
\begin{equation*}
  r\left(x^{(m)}\right)<2^{-m}r\left(x^{(0)}\right)\quad\text{for }m\ge1,\quad
  \sum_{m=0}^\infty\abs{x^{(m+1)}-x^{(m)}}<2j\,r\left(x^{(0)}\right)<\infty,
\end{equation*}
and hence $x^{(m)}$ would converge to some point $x_*\in\R^n$ with $b(x_*)=\lim_{m\to\infty}b(x^{(m)})\ge\max\{j,M_0\}$. At the same time, the points $\widehat{x}^{(m)}$ satisfying $\abs{\widehat{x}^{(m)}-x^{(m)}}=r(x^{(m)})\to0$ and $b(\widehat{x}^{(m)})=\theta b(x^{(m)})$ would also converge to $x_*$. By continuity of $b$, we would get that $b(x_*)=\theta b(x_*)$ with $\theta>1$ and $b(x_*)>0$, which is a contradiction. So the iteration must terminate after finitely many steps at some point $x_j$ satisfying \eqref{eq:doubling-preserve}.

\medskip\noindent\textbf{Step~2.} \textit{Extraction of a smooth limit along $\mathcal{O}$.}
For each $j\ge1$, define on $\R^n$
\begin{equation*}
  H_j(z):=M_j^{-1}D^2u(x_j+R_j z),\quad
  \beta_j(z):=M_j^{-1}b(x_j+R_j z)=\left(-\lambda_n(H_j(z))\right)_+.
\end{equation*}
Then $\beta_j(0)=1$, and by definition of $R_j=r(x_j)$ there exists $z_j\in\partial B_1$ such that $\beta_j(z_j)=\theta$. By \eqref{eq:doubling-preserve}, whenever $\abs{z}\le j$ and $\beta_j(z)\ge1$, we have $\sup_{B_{1/2}(z)}\beta_j\le\theta\beta_j(z)$.

Fix any radius $L\ge1$ and take $j>L+1$. Set $N_L:=\lceil 4L\rceil$, and for any $z\in B_L$ define $p_i:=\frac{i}{N_L}z$ for $0\le i\le N_L$. Note that $\abs{p_{i+1}-p_i}\le 1/4$ for $0\le i<N_L$. Suppose that $\beta_j(p_{i+1})>1$. If $\beta_j(p_i)\ge1$, we take $q:=p_i$; if $\beta_j(p_i)<1$, we choose $q\in[p_i,p_{i+1}]$ with $\beta_j(q)=1$ by continuity. In either case we have $p_{i+1}\in B_{1/2}(q)$, and local doubling on $B_{1/2}(q)$ implies that
\begin{equation*}
  \max\left\{1,\beta_j(p_{i+1})\right\}\le\theta\max\left\{1,\beta_j(p_i)\right\}.
\end{equation*}
This inequality also holds when $\beta_j(p_{i+1})\le1$. By induction from $\beta_j(0)=1$, it follows that $\sup_{B_L}\beta_j\le\theta^{N_L}$.

Applying \eqref{eq:scale-inv-est} on $B_{R_j/2}(x_j+R_j w)$ and rescaling for every $w\in B_L\cap\{\beta_j\ge1\}$, we obtain a constant $C(L)>0$ independent of $j$ such that
\begin{equation}\label{eq:Hj-holder-on-top}
  \norm{H_j}_{L^\infty(B_{\rho/2}(w))}+[H_j]_{C^\alpha(B_{\rho/2}(w))}\le C(L)
  \quad\text{for all }w\in B_L\cap\{\beta_j\ge1\}.
\end{equation}

For any $w_1,w_2\in B_L$ with $\abs{w_1-w_2}<\rho/2$, either $\beta_j(w_1),\beta_j(w_2)\le1$, or we can assume that $\beta_j(w_1)\ge\beta_j(w_2)$ with $\beta_j(w_1)>1$, in which case it follows from \eqref{eq:Hj-holder-on-top} on $B_{\rho/2}(w_1)$ that
\begin{equation*}
  \abs{(\beta_j(w_1)-1)_+-(\beta_j(w_2)-1)_+}
  \le\abs{\beta_j(w_1)-\beta_j(w_2)}
  \le\norm{H_j(w_1)-H_j(w_2)}
  \le C(L)\abs{w_1-w_2}^\alpha.
\end{equation*}
Hence $\{(\beta_j-1)_+\}_{j>L+1}$ is uniformly bounded and equicontinuous on $B_L$.

Passing to a diagonal subsequence, we obtain $z_j\to z_\infty\in\partial B_1$ and $(\beta_j-1)_+\to h$ locally uniformly on $\R^n$, where $h\in C(\R^n)$ satisfies
\begin{equation*}
  h\ge0\quad\text{on }\R^n,\quad
  h(0)=0,\quad
  h(z_\infty)=\theta-1>0.
\end{equation*}
Set $\Omega:=\{z\in\R^n:h(z)>0\}$ and $\beta(z):=1+h(z)>1$ on $\Omega$. On every compact subset $K\subset\Omega$, we have $\beta_j\ge 1+\frac12\inf_K h>1$ for all sufficiently large $j$. By \eqref{eq:Hj-holder-on-top} and a further diagonal subsequence, $H_j\to H$ locally uniformly on $\Omega$.

On $K$, we have that $b(x_j+R_j z)=M_j\beta_j(z)\ge M_j\to\infty$, and hence \eqref{eq:global-orbit-pinch} implies that $\dist(H(z)/\beta(z),\mathcal{O})=0$ for all $z\in\Omega$. At each $z\in\Omega$, we can write
\begin{equation}\label{eq:H-cone-form}
  H(z)=\beta(z)\left(a_*I_n-(a_*+1)e(z)e(z)^\T\right),
\end{equation}
where $e(z)\in\R^n$ is a unit eigenvector corresponding to the simple negative eigenvalue $-\beta(z)<0$.

On any ball $B_r(w)\Subset\Omega$, the normalized potentials
\begin{equation*}
  \Phi_j(z):=\frac{u(x_j+R_j z)-u(x_j+R_j w)-R_j\,Du(x_j+R_j w)\cdot(z-w)}{M_j R_j^2}
\end{equation*}
satisfy $D^2\Phi_j=H_j$, $\Phi_j(w)=0$, $D\Phi_j(w)=0$, and $F(D^2\Phi_j)=M_j^{-k}$. By \eqref{eq:Hj-holder-on-top} and \eqref{eq:DFAstar-pos}, the matrices $DF(H_j)$ have uniform ellipticity constants and uniform $C^\alpha$ bounds on $B_r(w)$. Differentiating $F(D^2\Phi_j)=M_j^{-k}$ once, we get that
\begin{equation*}
  \sum_{p,q=1}^n F^{pq}(H_j)\,\partial_{pq}(\partial_m\Phi_j)=0,
  \quad 1\le m\le n.
\end{equation*}
As $D\Phi_j(w)=0$, we have $\sup_{B_r(w)}\abs{D\Phi_j}\le r\sup_{B_r(w)}\norm{H_j}$. By \cite[Theorem~6.2]{GT01}, the derivatives $\partial_m\Phi_j$ are uniformly bounded in $C^{2,\alpha}$ on smaller balls, and hence $H_j$ and $DF(H_j)$ are uniformly bounded in $C^{1,\alpha}$ there. Differentiating the linear equation and iterating on smaller balls as in \cite[Theorem~6.17]{GT01}, we obtain uniform bounds of every order on compact subballs. All subsequential limits have Hessian $H$ and the same value and gradient at $w$, and it follows that $\Phi_j\to\Phi_\infty$ in $C^\infty_{\loc}(B_r(w))$ with $D^2\Phi_\infty=H$. In particular, $H\in C^\infty(\Omega;\Sym(n))$, $\beta\in C^\infty(\Omega)$, and near each point of $\Omega$ the unit eigenvector field $e$ in \eqref{eq:H-cone-form} can be chosen smooth.

\medskip\noindent\textbf{Step~3.} \textit{Codazzi compatibility and finite-distance blow-up contradiction.}
Let $\Omega_0$ be the connected component of $\Omega$ containing $z_\infty$. Note that $0\notin\Omega$, which implies that $\partial\Omega_0\ne\varnothing$ and $h=0$ on $\partial\Omega_0$. On the other hand, we have that $h(z_\infty)=\theta-1>0$, and hence $\beta=1+h$ is not constant on $\Omega_0$.

On any open ball $U\Subset\Omega_0$ admitting a smooth unit eigenvector field $e$ in \eqref{eq:H-cone-form}, it follows from $H=D^2\Phi_\infty$ that $(\partial_X H)Y=(\partial_Y H)X$ for all $X,Y\in\R^n$. Differentiating \eqref{eq:H-cone-form}, we have
\begin{equation*}
  (\partial_X H)Y=(X\cdot D\beta)\left(a_*Y-(a_*+1)(e\cdot Y)e\right)
  -(a_*+1)\beta\left((\partial_X e\cdot Y)e+(e\cdot Y)\partial_X e\right).
\end{equation*}
Since $n\ge3$, for any unit vector $X\perp e(z)$ at $z\in U$, we can choose a unit vector $Y\perp\operatorname{span}\{e(z),X\}$. Taking the inner product of $(\partial_X H)Y=(\partial_Y H)X$ with $Y$, we see that $a_*(X\cdot D\beta)=0$, and it follows that $X\cdot D\beta=0$ for every $X\perp e$.

Next, take any unit vector $X\perp e$ and $Y=e$. Using $X\cdot D\beta=0$ and $\partial_X e\cdot e=0$, we obtain that
\begin{equation*}
  -(a_*+1)\beta\,\partial_X e=(e\cdot D\beta)a_*X-(a_*+1)\beta(\partial_e e\cdot X)e.
\end{equation*}
Taking the inner product with $e$, we get that $\partial_e e\cdot X=0$ for all $X\perp e$. Note that $\partial_e e\cdot e=0$ as well, and hence $\partial_e e=0$. Equating the components orthogonal to $e$, we obtain that $\partial_X e=\nu\Pi X$ for every vector $X\in\R^n$, where $\Pi:=I_n-e e^\T$ and
\begin{equation*}
  \nu:=-\frac{a_*}{a_*+1}\,\frac{e\cdot D\beta}{\beta}
  =-\frac{a_*}{a_*+1}\,e\cdot D(\log\beta).
\end{equation*}
From $\partial_e e=0$, we see that $\partial_e(\Pi X)=0$ for every constant vector $X\in\R^n$. Commuting Euclidean directional derivatives, we obtain
\begin{equation*}
  (e\cdot D\nu)\Pi X=\partial_e(\nu\Pi X)=\partial_e(\partial_X e)
  =\partial_X(\partial_e e)-\partial_{\partial_X e}e
  =-\nu\,\partial_{\Pi X}e=-\nu^2\Pi X.
\end{equation*}
Evaluating on a unit vector $X\perp e$, we obtain $e\cdot D\nu+\nu^2=0$.

Consider now the nonempty open set $\Omega_1:=\{z\in\Omega_0:D\beta(z)\ne0\}$. Note that $D\beta$ is parallel to the negative eigendirection everywhere on $\Omega_1$. Then the vector field $e(z):=D\beta(z)/\abs{D\beta(z)}$ is smooth on $\Omega_1$ and satisfies $e\cdot D\beta=\abs{D\beta}>0$ and $\nu=-\frac{a_*}{a_*+1}\frac{\abs{D\beta}}{\beta}<0$.

Pick $z_0\in\Omega_1$, put $e_0:=e(z_0)$, $\nu_0:=\nu(z_0)<0$, and $S_*:=-1/\nu_0>0$, and let $\gamma:[0,T)\to\Omega_1$ be the maximal forward integral curve of $e$ in $\Omega_1$ starting at $z_0$:
\begin{equation*}
  \gamma'(s)=e\left(\gamma(s)\right),\quad \gamma(0)=z_0.
\end{equation*}
Then $\gamma''(s)=(\partial_{e(\gamma(s))}e)(\gamma(s))=0$ on $[0,T)$, and it follows that $e(\gamma(s))\equiv e_0$ and $\gamma(s)=z_0+s e_0$ for all $s\in[0,T)$. Along $\gamma$, we have
\begin{equation*}
  \frac{\dd}{\dd s}\nu\left(\gamma(s)\right)=-\nu\left(\gamma(s)\right)^2
  \quad\text{and}\quad
  \frac{\dd}{\dd s}\log\beta\left(\gamma(s)\right)=-\frac{a_*+1}{a_*}\nu\left(\gamma(s)\right).
\end{equation*}
Integrating the first equation and using $\nu_0<0$, we see that $T\le S_*$; integrating the second equation, we obtain
\begin{equation*}
  \nu\left(\gamma(s)\right)=\frac{\nu_0}{1+\nu_0 s},\quad
  \beta\left(\gamma(s)\right)=\beta(z_0)(1+\nu_0 s)^{-(a_*+1)/a_*}
  \quad\text{for all }s\in[0,T).
\end{equation*}
Suppose that $T<S_*$. Then $\gamma(s)\to z_T:=z_0+T e_0\in\R^n$ as $s\uparrow T$. By continuity, we have
\begin{equation*}
  1+h(z_T)=\beta(z_0)(1+\nu_0 T)^{-(a_*+1)/a_*}>\beta(z_0)>1,
\end{equation*}
and hence $z_T\in\overline{\Omega_0}\cap\Omega=\Omega_0$. On $\Omega_0$, the function $\beta$ is smooth and satisfies
\begin{equation*}
  \abs{D\beta(z_T)}=-\frac{a_*+1}{a_*}\frac{\nu_0}{1+\nu_0 T}\,\beta(z_T)>0.
\end{equation*}
Thus $z_T\in\Omega_1$, contradicting the maximality of $T$.

We conclude that $T=S_*$. Letting $s\uparrow S_*$, we have $1+h(z_0+s e_0)=\beta(\gamma(s))\to\infty$, which contradicts the continuity of $h$ at $z_0+S_*e_0\in\R^n$. This proves that $B<\infty$.
\end{proof}

\begin{proof}[Proof of Theorem~\ref{thm:psh-phase} and Corollary~\ref{cor:2psh-semiconvex}]
For every $\tau>a_*=k/(n-k)$, we have that $\frac{j}{n-j}\le a_*<\tau$ for $1\le j\le k$, and it follows from \eqref{eq:sigma-tau-minus1} that $(\tau\one_{n-1},-1)\in\G_k$. The quadratic polynomial $u_\tau(x):=\frac12 x^\T H_\tau x$ with
\begin{equation*}
  H_\tau:=\sigma_k\left(\tau\one_{n-1},-1\right)^{-1/k}\diag\left(\tau I_{n-1},-1\right)
\end{equation*}
then solves \eqref{eq:main-pde} and satisfies $S_s(\lambda(H_\tau))=\sigma_k(\tau\one_{n-1},-1)^{-1/k}((s-1)\tau-1)$ and
\begin{equation*}
  -\lambda_n(H_\tau)=\left[\binom{n-1}{k}\tau^{k-1}(\tau-a_*)\right]^{-1/k}.
\end{equation*}

For Theorem~\ref{thm:psh-phase}\textup{(i)--(ii)}, let $1<s\le n/k$ and suppose that $u\in C^2(\R^n)$ satisfies $\sigma_k(\lambda(D^2u))=1$ and $S_s(\lambda(D^2u))\ge0$ in $\R^n$. By Remark~\ref{rem:riesz-sl-comparison}, $u$ is $k$-admissible, and thus $u$ solves \eqref{eq:main-pde}.

When $1<s<n/k$, applying Lemma~\ref{lem:ps-pinch}\textup{(i)} to $\mu=\lambda(D^2u(x))/b(x)$ at any $x\in\{b>0\}$, we get that $b(x)^{-1}\ge B_{n,k,s}^{-1}$, and thus $B\le B_{n,k,s}$. Taking $\tau=c_s=(s-1)^{-1}>a_*$ in $u_\tau$ above and using \eqref{eq:vcs-sigma}, we obtain that $S_s(\lambda(H_{c_s}))=0$ and $-\lambda_n(H_{c_s})=B_{n,k,s}$.

When $s=n/k$, along any sequence $\{x_\ell\}\subset\{b>0\}$ with $b(x_\ell)\to\infty$, we see from Lemma~\ref{lem:ps-pinch}\textup{(ii)} and \eqref{eq:dist-orbit-eig} that \eqref{eq:global-orbit-pinch} holds, and Proposition~\ref{prop:blowup-exclusion} implies that $B<\infty$.

For Theorem~\ref{thm:psh-phase}\textup{(iii)}, when $n/k\le s\le n$ and $\tau>a_*$, we have that $(s-1)\tau\ge\tau/a_*>1$; hence $S_s(\lambda(H_\tau))>0$ and $-\lambda_n(H_\tau)\to\infty$ as $\tau\downarrow a_*$. Taking $s=2$ in Theorem~\ref{thm:psh-phase} and noting that
\begin{equation*}
  \frac{n-2k}{n}\binom{n}{k}=\binom{n-1}{k}-\binom{n-1}{k-1},
\end{equation*}
we obtain Corollary~\ref{cor:2psh-semiconvex}.
\end{proof}

\begin{corollary}\label{cor:s1s3-semiconvex}
Let $n\ge5$ and $2\le k\le n/2$. Every $u\in C^2(\R^n)$ satisfying $\sigma_k(\lambda(D^2u))=1$ in $\R^n$ and \eqref{eq:s1-s3} solves \eqref{eq:main-pde} and satisfies $B<\infty$.
\end{corollary}

\begin{proof}
By Lemma~\ref{lem:s1s3-pinch}\textup{(ii)}, $u$ solves \eqref{eq:main-pde}. When $n\ge2k+1$, which includes all $n\ge5$ for $k=2$, it follows from Lemma~\ref{lem:s1s3-pinch}\textup{(ii)} that $B\le B_{n,k}<\infty$. When $n=2k$, we have that $k\ge3$ due to $n\ge5$; we see from Lemma~\ref{lem:s1s3-pinch}\textup{(ii)} and \eqref{eq:dist-orbit-eig} that \eqref{eq:global-orbit-pinch} holds with $a_*=1$, and Proposition~\ref{prop:blowup-exclusion} implies that $B<\infty$.
\end{proof}

\begin{proposition}\label{prop:low-order-rigidity}
Let $n\ge3$ and let $u\in C^2(\R^n)$ satisfy $\sigma_k(\lambda(D^2u))=1$ in $\R^n$.
\begin{enumerate}[label=\textup{(\roman*)}]
  \item If $k=1$ and \eqref{eq:s1-s3} holds, then $B\le\frac{1}{n-2}$ and $u$ is a quadratic polynomial. The bound is sharp.
  \item Suppose that $k=2$. Then $u$ is a quadratic polynomial if either of the following conditions holds:
  \begin{enumerate}[label=\textup{(\alph*)}]
    \item there exists $s\in(1,n/2]$ such that $S_s(\lambda(D^2u))\ge0$ throughout $\R^n$;
    \item $n\ge5$ and \eqref{eq:s1-s3} holds.
  \end{enumerate}
\end{enumerate}
\end{proposition}

\begin{proof}
(i) Note that $\Delta u=1$ in $\R^n$. Then the function $u-\frac{1}{2n}\abs{x}^2\in C^2(\R^n)$ is harmonic on $\R^n$, which implies that $u\in C^\infty(\R^n)$. At each point $x\in\{b>0\}$, writing $\lambda_i:=\lambda_i(D^2u(x))$, we see from \eqref{eq:s1-s3} that $\lambda_{n-2}+\lambda_{n-1}\ge 2b(x)$ and $\lambda_i\ge\lambda_{n-2}\ge b(x)$ for $1\le i\le n-3$. Summing the eigenvalues, we obtain
\begin{equation*}
  1=\sum_{i=1}^{n-3}\lambda_i+\lambda_{n-2}+\lambda_{n-1}-b(x)
  \ge(n-3)b(x)+2b(x)-b(x)=(n-2)b(x),
\end{equation*}
with equality for $u(x)=\frac{1}{2(n-2)}(x_1^2+\cdots+x_{n-1}^2-x_n^2)$. For every unit vector $e\in\R^n$, we have that $D^2u\ge -\frac{1}{n-2}I_n$, and hence $u_{ee}+\frac{1}{n-2}$ is nonnegative and harmonic on $\R^n$. By the classical Liouville theorem for nonnegative harmonic functions, $u_{ee}$ is constant on $\R^n$, and it follows by polarization that $D^2u$ is constant on $\R^n$.

(ii) In case~\textup{(a)}, $u$ solves \eqref{eq:main-pde} by Remark~\ref{rem:riesz-sl-comparison} and satisfies $B<\infty$ by Theorem~\ref{thm:psh-phase}\textup{(i)--(ii)}. In case~\textup{(b)}, both conclusions follow from Corollary~\ref{cor:s1s3-semiconvex}. Thus we have that $u\in C^\infty(\R^n)$ by Lemma~\ref{lem:prelim-reg}\textup{(i)}, and the semiconvex rigidity theorem of Shankar and Yuan \cite[Theorem~1.1]{SY22} implies that $u$ is a quadratic polynomial.
\end{proof}

\section{Second variation of the smallest eigenvalue}\label{sec:third-deriv}

Throughout this section, let $k\ge3$ with $n\ge2k$, and suppose that $u\in C^2(\R^n)$ satisfies \eqref{eq:main-pde}, \eqref{eq:s1-s3}, and $0<B<\infty$, where $b$ and $B$ are defined in \eqref{eq:b-B-def}. By Lemma~\ref{lem:prelim-reg}\textup{(i)}, we have that $u\in C^\infty(\R^n)$. Denote by
\begin{equation}\label{eq:L-linearized}
  \LL:=\sum_{i,j=1}^n F^{ij}(D^2u)\,\partial_{ij}
\end{equation}
the linearized operator of \eqref{eq:main-pde} at $u$, where $F^{ij}$ is defined in Section~\ref{sec:critical-semiconvex}.

\begin{lemma}\label{lem:Kd0-compact}
Let $k\ge3$ with $n\ge2k$, and suppose that $u\in C^2(\R^n)$ satisfies \eqref{eq:main-pde}, \eqref{eq:s1-s3}, and $0<B<\infty$. For every $d_0\in(0,B)$, set
\begin{equation}\label{eq:Md0-def}
  M(d_0):=3B+\frac{n-k}{\binom{n-2}{k-2}}\,d_0^{-(k-1)}.
\end{equation}
Then the set
\begin{equation}\label{eq:Kd0-def}
  \mathcal{K}_{d_0}:=\left\{A\in\Sym(n):\begin{aligned}
    &\lambda(A)\in\G_k,\ \sigma_k\left(\lambda(A)\right)=1,\ d_0\le -\lambda_n(A)\le B,\\
    &\lambda_{n-2}(A)+\lambda_{n-1}(A)+2\lambda_n(A)\ge0,\ \norm{A}\le M(d_0)
  \end{aligned}\right\}
\end{equation}
is a compact subset of $\{A\in\Sym(n):\lambda(A)\in\G_k,\ \sigma_k(\lambda(A))=1\}$ satisfying $D^2u(\{b\ge d_0\})\subset\mathcal{K}_{d_0}$ and $\lambda_{n-2}(A)\ge -\lambda_n(A)\ge d_0$ for all $A\in\mathcal{K}_{d_0}$.
\end{lemma}

\begin{proof}
Every $A\in\mathcal{K}_{d_0}$ satisfies $2\lambda_{n-2}(A)\ge\lambda_{n-2}(A)+\lambda_{n-1}(A)\ge -2\lambda_n(A)\ge 2d_0$. By Lemma~\ref{lem:implicit-tau-global}, the level set $\{A\in\Sym(n):\lambda(A)\in\G_k,\ \sigma_k(\lambda(A))=1\}=\mathcal{E}_1^{-1}(\{0\})$ is closed in $\Sym(n)$. Thus $\mathcal{K}_{d_0}$ is closed and bounded in $\Sym(n)$, and hence it is compact. For any $x\in\{b\ge d_0\}$, applying \eqref{eq:s1s3-lower} in Lemma~\ref{lem:s1s3-pinch}\textup{(i)} to $\mu=\lambda(D^2u(x))/b(x)$ with $c\le3$ and $b(x)\in[d_0,B]$, we see that
\begin{equation*}
  b(x)^{-k}\ge\frac{\binom{n-2}{k-2}}{n-k}\,\frac{\lambda_1(D^2u(x))-3b(x)}{b(x)}.
\end{equation*}
It follows that $\lambda_1(D^2u(x))\le M(d_0)$ and $D^2u(x)\in\mathcal{K}_{d_0}$.
\end{proof}

By Lemma~\ref{lem:Kd0-compact}, at any $x_0\in\{b>0\}$ we have that $\lambda_{n-2}(D^2u(x_0))\ge b(x_0)>0$, which implies that $\lambda_n(D^2u(x_0))$ has multiplicity $1$ or $2$. For $\mu\in\R^n$ and $J\subset\{1,\ldots,n\}$, write $\mu|J\in\R^{n-\abs{J}}$ for the vector obtained by omitting the entries indexed by $J$, abbreviated as $\mu|i$ and $\mu|ij$ when $J=\{i\}$ and $J=\{i,j\}$. For $\lambda=(\lambda_1,\ldots,\lambda_n)\in\G_k$ with $\lambda_1\ge\cdots\ge\lambda_{n-2}>0$ and $\lambda_{n-2}\ge\lambda_{n-1}\ge\lambda_n=-\beta<0$, put $I:=\{i\in\{1,\ldots,n-1\}:\lambda_i>-\beta\}$ and define
\begin{equation*}
  f_i(\lambda):=\sigma_{k-1}(\lambda|i)\quad 1\le i\le n,\quad
  f_{ij}(\lambda):=\sigma_{k-2}(\lambda|ij)\quad 1\le i\ne j\le n,
\end{equation*}
abbreviated as $f_i$ and $f_{ij}$ when $\lambda$ is fixed, and set
\begin{equation*}
  B_{ijn}(\lambda):=2\left(-f_{ij}+\frac{f_i}{\lambda_j+\beta}+\frac{f_j}{\lambda_i+\beta}\right),
  \quad i,j\in I,\ i<j.
\end{equation*}
When $\lambda_{n-1}>-\beta$, we have that $I=\{1,\ldots,n-1\}$, and we define the quadratic form $B_n(\lambda)$ on $\R^n$ for $z=(z_1,\ldots,z_n)^\T\in\R^n$ by
\begin{equation}\label{eq:Bn-def}
  B_n(\lambda)[z]:=\sum_{1\le i\ne j\le n-1}f_{ij}z_i z_j+2\sum_{i=1}^{n-1}\frac{f_i}{\lambda_i+\beta}z_i^2+2z_n\sum_{i=1}^{n-1}f_{in}z_i.
\end{equation}

\begin{lemma}\label{lem:LFb-identity}
Let $3\le k\le n-1$, let $u\in C^\infty(\R^n)$ solve \eqref{eq:main-pde}, and let $\psi\in C^2$ touch $b$ from above at $x_0\in\{b>0\}$ with $\lambda_{n-2}(D^2u(x_0))>0$. Put $\beta:=b(x_0)>0$, choose orthonormal coordinates centered at $x_0$ such that $D^2u(x_0)=\diag(\lambda_1,\ldots,\lambda_n)$ with $\lambda_1\ge\cdots\ge\lambda_n=-\beta$, and set $z^{(n)}:=(u_{11n}(x_0),\ldots,u_{nnn}(x_0))^\T\in\R^n$. Then
\begin{equation*}
  f_i>0\quad 1\le i\le n,\quad
  f_{ij}>0\quad 1\le i\ne j\le n,\quad
  \sum_{i=1}^n f_i u_{iia}(x_0)=0\quad 1\le a\le n,
\end{equation*}
and the following assertions hold:
\begin{enumerate}[label=\textup{(\roman*)}]
  \item If $\lambda_{n-1}>-\beta$, then $\partial_a\psi(x_0)=-u_{nna}(x_0)$ for $1\le a\le n$, and
  \begin{equation}\label{eq:LFb-simple}
    \LL\psi(x_0)\ge B_n(\lambda)\left[z^{(n)}\right]
    +\sum_{i=1}^{n-1}\frac{2f_i}{\lambda_i+\beta}\left(\partial_i\psi(x_0)\right)^2
    +\sum_{1\le i<j\le n-1}B_{ijn}(\lambda)\,u_{ijn}(x_0)^2.
  \end{equation}
  \item If $\lambda_{n-1}=-\beta$, then $u_{n-1,n-1,n}(x_0)=u_{nnn}(x_0)=0$, $\partial_{n-1}\psi(x_0)=\partial_n\psi(x_0)=0$, and
  \begin{equation}\label{eq:LFb-double}
    \begin{aligned}
      \LL\psi(x_0)&\ge\sum_{1\le i\ne j\le n-2}f_{ij}u_{iin}(x_0)u_{jjn}(x_0)
      +2\sum_{i=1}^{n-2}\frac{f_i}{\lambda_i+\beta}u_{iin}(x_0)^2\\
      &\quad+\sum_{i=1}^{n-2}\frac{2f_i}{\lambda_i+\beta}\left(\partial_i\psi(x_0)\right)^2
      +\sum_{1\le i<j\le n-2}B_{ijn}(\lambda)\,u_{ijn}(x_0)^2.
    \end{aligned}
  \end{equation}
\end{enumerate}
\end{lemma}

\begin{proof}
By ellipticity on $\G_k$ \cite{CNS85,Garding59} and the coordinate-deletion property in Remark~\ref{rem:2psh-vs-semiconvex}, we have that $f_i>0$ and $\lambda|i\in\G_{k-1}$ for $1\le i\le n$. Note that $k-1\ge2$; ellipticity of $\sigma_{k-1}$ on $\G_{k-1}$ then implies that $f_{ij}>0$ for all $1\le i\ne j\le n$.

Write $u_{ija}:=u_{ija}(x_0)$. Expanding all $k\times k$ principal minors of $\diag(\lambda)+tM$ as $t\to0$ for $M\in\Sym(n)$, we have
\begin{equation*}
  \sigma_k\left(\lambda\left(\diag(\lambda)+tM\right)\right)
  =\sigma_k(\lambda)+t\sum_{p=1}^n f_p M_{pp}
  +t^2\sum_{1\le p<q\le n}f_{pq}\left(M_{pp}M_{qq}-M_{pq}^2\right)+O(t^3).
\end{equation*}
In particular, $F^{ab}(D^2u(x_0))=f_a\delta_{ab}$. Differentiating $\sigma_k(\lambda(D^2u(x)))=1$ once in $x_a$ and twice in $x_n$ at $x_0$, and using $u_{aann}(x_0)=u_{nnaa}(x_0)$, we obtain $f_1 u_{11a}+\cdots+f_n u_{nna}=0$ for $1\le a\le n$ and
\begin{equation}\label{eq:fourth-deriv-elim}
  -\sum_{a=1}^n f_a u_{nnaa}(x_0)
  =\sum_{1\le p\ne q\le n}f_{pq}u_{ppn}u_{qqn}-2\sum_{1\le p<q\le n}f_{pq}u_{pqn}^2.
\end{equation}
For every $i\in I$, expanding $f_n=\sigma_{k-1}(\lambda|n)$ in $\lambda_i$ and $f_i=\sigma_{k-1}(\lambda|i)$ in $\lambda_n=-\beta$, we obtain that
\begin{equation}\label{eq:fn-minus-fi}
  f_n-f_i=(\lambda_i+\beta)f_{in},\quad
  \frac{f_n}{\lambda_i+\beta}-f_{in}=\frac{f_i}{\lambda_i+\beta}.
\end{equation}

Near $x_0$, we have that $\psi(x)+\xi^\T D^2u(x)\xi\ge b(x)+\lambda_n(D^2u(x))=0$ for every unit vector $\xi\in\R^n$. Recall the standard basis $\{e_1,\ldots,e_n\}$ of $\R^n$. When $\lambda_{n-1}>-\beta$, taking $\xi=e_n$ achieves equality at $x_0$, and first-order optimality implies that $\partial_a\psi(x_0)=-u_{nna}$ for $1\le a\le n$. When $\lambda_{n-1}=-\beta$, equality holds at $x_0$ for every unit vector $\xi\in\operatorname{span}\{e_{n-1},e_n\}$, and by first-order optimality we have that
\begin{equation*}
  \partial_a\psi(x_0)=-\sum_{\alpha,\gamma\in\{n-1,n\}}\xi_\alpha\xi_\gamma u_{\alpha\gamma a},
  \quad 1\le a\le n.
\end{equation*}
Note that the left-hand side does not depend on the unit vector $\xi\in\operatorname{span}\{e_{n-1},e_n\}$, and it follows that
\begin{equation*}
  u_{n-1,n-1,a}=u_{nna}=-\partial_a\psi(x_0),\quad
  u_{n-1,n,a}=0,
  \quad 1\le a\le n.
\end{equation*}
Setting $a=n$ and $a=n-1$ in these relations shows that $u_{nn,n-1}=u_{n-1,n,n}=0$, $u_{n-1,n-1,n}=u_{nnn}=0$, and $\partial_{n-1}\psi(x_0)=\partial_n\psi(x_0)=0$.

In both cases, for each $1\le a\le n$, define along $x(s):=x_0+s e_a$
\begin{align*}
  \widetilde{\eta}(s)&:=e_n-s\sum_{i\in I}\frac{u_{ina}}{\lambda_i+\beta}e_i,\quad
  \eta(s):=\frac{\widetilde{\eta}(s)}{\abs{\widetilde{\eta}(s)}},\\
  g_a(s)&:=\psi(x_0+s e_a)+\eta(s)^\T D^2u(x_0+s e_a)\eta(s).
\end{align*}
Note that $g_a(s)\ge0$ near $s=0$ and $g_a(0)=0$, which implies that $g_a''(0)\ge0$. Using $e_n\cdot\eta''(0)=-\sum_{i\in I}u_{ina}^2/(\lambda_i+\beta)^2$, we compute
\begin{equation*}
  0\le g_a''(0)=\partial_{aa}\psi(x_0)+u_{nnaa}(x_0)
  +2\sum_{i\in I}\frac{(\lambda_i+\beta)u_{ina}^2}{(\lambda_i+\beta)^2}
  -4\sum_{i\in I}\frac{u_{ina}^2}{\lambda_i+\beta}.
\end{equation*}
It follows that
\begin{equation*}
  \partial_{aa}\psi(x_0)\ge -u_{nnaa}(x_0)+2\sum_{i\in I}\frac{u_{ina}^2}{\lambda_i+\beta},
  \quad 1\le a\le n.
\end{equation*}
Multiply by $f_a>0$ and sum over $1\le a\le n$. After substituting \eqref{eq:fourth-deriv-elim}, the coefficient of $u_{ijn}^2$ for $i,j\in I$ with $i<j$ is
\begin{equation*}
  -2f_{ij}+\frac{2f_i}{\lambda_j+\beta}+\frac{2f_j}{\lambda_i+\beta}=B_{ijn}(\lambda),
\end{equation*}
and for $i\in I$ the coefficient of $u_{inn}^2=(-\partial_i\psi(x_0))^2$ is, by \eqref{eq:fn-minus-fi},
\begin{equation*}
  -2f_{in}+\frac{2f_n}{\lambda_i+\beta}=\frac{2f_i}{\lambda_i+\beta}.
\end{equation*}
If $\lambda_{n-1}>-\beta$, the terms involving $u_{iin}$ and $u_{nnn}$ form $B_n(\lambda)[z^{(n)}]$ in \eqref{eq:Bn-def}, which proves \eqref{eq:LFb-simple}. If $\lambda_{n-1}=-\beta$, then $u_{n-1,n,a}=0$ for every $1\le a\le n$ and $u_{n-1,n-1,n}=u_{nnn}=0$; only the diagonal entries $u_{iin}$ with $1\le i\le n-2$ appear in the quadratic form, which proves \eqref{eq:LFb-double}.
\end{proof}

To bound the right-hand sides of \eqref{eq:LFb-simple} and \eqref{eq:LFb-double} uniformly across simple and double negative eigenvalues, let $\mu=(\mu_1,\ldots,\mu_n)\in\G_k$ satisfy $\mu_1\ge\cdots\ge\mu_{n-1}\ge\mu_n=-1$ and $\mu_{n-2}+\mu_{n-1}\ge2$, which implies that $\mu_{n-2}\ge1$. Define $\widetilde{J}(\mu)\in\Sym(n-1)$ by setting, for $1\le i\ne\ell\le n-2$,
\begin{equation}\label{eq:Jtilde-def}
  \begin{aligned}
    \widetilde{J}_{ii}(\mu)&:=2(1+\mu_i)\sigma_{k-1}(\mu|i),\quad
    \widetilde{J}_{i\ell}(\mu):=(1+\mu_i)(1+\mu_\ell)\sigma_{k-2}(\mu|i\ell),\\
    \widetilde{J}_{i,n-1}(\mu)&:=(1+\mu_i)\sqrt{1+\mu_{n-1}}\,\sigma_{k-2}\left(\mu|\{i,n-1\}\right),\\
    \widetilde{J}_{n-1,n-1}(\mu)&:=2\sigma_{k-1}\left(\mu|\{n-1\}\right).
  \end{aligned}
\end{equation}
The map $\widetilde{J}(\mu)$ is continuous up to $\mu_{n-1}=-1$, where $\widetilde{J}_{i,n-1}(\mu)=0$ for $1\le i\le n-2$ and $\widetilde{J}_{n-1,n-1}(\mu)=2\sigma_{k-1}(\mu|\{n-1\})>0$.

Let $\beta>0$ and $\lambda:=\beta\mu$. When $\mu_{n-1}>-1$, put $\widetilde{D}(\mu):=\diag(1+\mu_1,\ldots,1+\mu_{n-2},\sqrt{1+\mu_{n-1}})$. For every $v\in\R^{n-1}$, we then have
\begin{equation}\label{eq:Bn-to-Jtilde}
  B_n(\lambda)\left[(v,0)\right]
  =\beta^{k-2}\left(\widetilde{D}(\mu)^{-1}v\right)^\T\widetilde{J}(\mu)\left(\widetilde{D}(\mu)^{-1}v\right).
\end{equation}
When $\mu_{n-1}=-1$, for every $w=(w_1,\ldots,w_{n-2})^\T\in\R^{n-2}$, define $\tilde{w}:=(\tilde{w}_1,\ldots,\tilde{w}_{n-2},0)^\T\in\R^{n-1}$ by $\tilde{w}_i:=w_i/(1+\mu_i)$ for $1\le i\le n-2$. By direct substitution, we have
\begin{equation}\label{eq:double-to-Jtilde}
  \sum_{1\le i\ne j\le n-2}f_{ij}(\lambda)w_i w_j
  +2\sum_{i=1}^{n-2}\frac{f_i(\lambda)}{\lambda_i+\beta}w_i^2
  =\beta^{k-2}\tilde{w}^\T\widetilde{J}(\mu)\tilde{w}.
\end{equation}

\begin{lemma}\label{lem:multiaffine-Jtilde}
Let $k\ge3$ with $n\ge2k$. For every $\mu=(\mu_1,\ldots,\mu_n)\in\G_k$ satisfying $\mu_1\ge\cdots\ge\mu_{n-1}\ge\mu_n=-1$ and $\mu_{n-2}+\mu_{n-1}\ge2$, the matrix $\widetilde{J}(\mu)$ in \eqref{eq:Jtilde-def} satisfies $\widetilde{J}(\mu)>0$.
\end{lemma}

\begin{proof}
Put $d:=n-k\ge k\ge3$. Recall $\one_m$ from Section~\ref{sec:prelim}, and write $0_m:=(0,\ldots,0)^\T\in\R^m$. Using the algebraic formulas in \eqref{eq:Jtilde-def} without ordering the first $n-2$ entries, extended by continuity to $(\one_{2k-1},-1)\in\partial\G_k$ when $n=2k$, we first expand in $(y_1,\ldots,y_{n-2})$ for vectors of the form
\begin{equation*}
  \mu=(c+y_1,\ldots,c+y_{n-2},1-s,-1),
  \quad c:=1+s,\quad 0\le s\le2,\quad y_i\ge0,
\end{equation*}
including $s=0$ in order to treat $\mu_{n-1}\ge1$ at the end. Set $z:=2+s$ and $w:=2-s$. Each entry of $\widetilde{J}(\mu)$ is multiaffine in $(y_1,\ldots,y_{n-2})$ of total degree at most $k$:
\begin{equation*}
  \widetilde{J}(\mu)=\sum_{\substack{S\subset\{1,\ldots,n-2\}\\0\le\abs{S}\le k}}\left(\prod_{m\in S}y_m\right)C_S.
\end{equation*}
Let $j:=\abs{S}$. When $j=k$, up to coordinate permutation we have $C_S=\diag(I_k+\one_k\one_k^\T,O_{d-1})\ge0$, where $O_{d-1}$ denotes the $(d-1)\times(d-1)$ zero matrix.

Assume now that $0\le j\le k-1$, and set $q:=k-j\in\{1,\ldots,k\}$, $r:=n-2-j=d+q-2\ge2$, and $h:=d-q\ge j$. Define
\begin{align*}
  a_i&:=\sigma_{q-i}\left(c\one_{r+1-i},-1\right),\quad 0\le i\le3,\\
  G_i&:=\sigma_{q-i}\left(c\one_{r-i},1-s,-1\right)=a_i-2s\,a_{i+1},\quad 0\le i\le2.
\end{align*}
Ordering $\{1,\ldots,n-1\}$ into $S$, $\{1,\ldots,n-2\}\setminus S$, and $\{n-1\}$, we extract the coefficient matrix $C_S$ from \eqref{eq:Jtilde-def} as
\begin{equation*}
  C_S=\begin{pmatrix}
    G_0(I_j+\one_j\one_j^\T) & zG_1\one_j\one_r^\T & \sqrt{w}\,a_1\one_j\\[4pt]
    zG_1\one_r\one_j^\T & z(2G_1-zG_2)I_r+z^2G_2\one_r\one_r^\T & z\sqrt{w}\,a_2\one_r\\[4pt]
    \sqrt{w}\,a_1\one_j^\T & z\sqrt{w}\,a_2\one_r^\T & 2a_1
  \end{pmatrix},
\end{equation*}
omitting the first block row and column when $j=0$.

On the zero-sum subspaces $\one_j^\perp\oplus\{0_r\}\oplus\{0\}$ for $j\ge2$ and $\{0_j\}\oplus\one_r^\perp\oplus\{0\}$, $C_S$ acts with eigenvalues $G_0$ and $z(2G_1-zG_2)$, respectively. Applying \eqref{eq:GNm-lower} with $(N,m)=(r,q)$, where $N+2-m=d\ge\max\{q,3\}$, $(r+1)-(2q-1)=d-q$, and $q\ge3$ whenever $d=q$, we obtain $G_0\ge0$, with $G_0>0$ if $s>0$ or $d>q$. For $2G_1-zG_2$, we have $2G_1-zG_2=2>0$ when $q=1$. For $q\ge2$, expanding $G_1$ in one copy of $c$ and using $2c-z=s$, we get
\begin{equation*}
  2G_1-zG_2=2\sigma_{q-1}\left(c\one_{r-2},1-s,-1\right)+sG_2.
\end{equation*}
When $d\ge4$ and $q\ge2$, we can apply \eqref{eq:GNm-lower} to the first term with $(N,m)=(r-2,q-1)$, where $N\ge2$ and $N+2-m=d-1\ge\max\{q-1,3\}$. We also have that $G_2\ge0$, which follows from \eqref{eq:GNm-lower} when $q\ge3$ and from $G_2=1$ when $q=2$. Thus $2G_1-zG_2\ge0$, with strict inequality if $s>0$ or $d>q$. When $d=3$, we see by direct evaluation that $2G_1-zG_2=2+s>0$ for $q=2$ and $2G_1-zG_2=s(4-s)\ge0$ for $q=3$. It follows that $z(2G_1-zG_2)\ge0$ in all cases, and $z(2G_1-zG_2)>0$ whenever $s>0$ or $d>q$.

Next, we will analyze the subspace spanned by the block-constant vectors $\frac{1}{j}(\one_j^\T,0_r^\T,0)^\T$ for $j\ge1$, $\frac{1}{rz}(0_j^\T,\one_r^\T,0)^\T$, and $(0_j^\T,0_r^\T,1)^\T$. Set $X:=dc-q+1=h+1+ds>0$. Then $a_1=\binom{r}{q-1}c^{q-2}X/d>0$ by \eqref{eq:sigma-tau-minus1} for $q\ge2$, and $a_1=\sigma_0=1$ for $q=1$. Put $\theta:=a_2/a_1$ and $\phi:=a_3/a_1$. Taking the Schur complement on this subspace with respect to $2a_1>0$ and dividing by $a_1$, we obtain the scalar $D$ when $j=0$ and the $2\times2$ matrix $\left(\begin{smallmatrix}A&\rho\\\rho&D\end{smallmatrix}\right)$ when $j\ge1$, where
\begin{align*}
  D&:=\frac{2(1-2s\theta)}{rz}+\frac{r-1}{r}(\theta-2s\phi)-\frac{w}{2}\theta^2,\\
  \rho&:=1-\left(1+\frac{3s}{2}\right)\theta,&\quad
  A&:=\frac{j+1}{j}\,\frac{G_0}{a_1}-\frac{w}{2}\quad\text{for }j\ge1.
\end{align*}
By \eqref{eq:sigma-tau-minus1} for positive orders and $\sigma_0=1$, $\sigma_m=0$ for $m<0$, for all $1\le q\le k$ we have
\begin{equation*}
  \frac{G_0}{a_1}=\frac{(r+1)c(X-1)}{qX}-2s,\quad
  \theta=\frac{(q-1)(X+1)}{rcX},\quad
  \phi=\frac{(q-1)(q-2)(X+2)}{r(r-1)c^2 X},
\end{equation*}
and hence
\begin{equation*}
  \theta^2-\phi=\frac{(q-1)\left[(r-q+1)(X+1)^2+r(q-2)\right]}{r^2(r-1)c^2 X^2}\ge0.
\end{equation*}
Indeed, the numerator vanishes for $q=1$, and both terms in brackets are nonnegative for $q\ge2$. As $\phi\ge0$, we have $0\le\phi\le\theta^2$. Note that $r\ge2(q-1)$ and $X\ge 1+3s$. Then $\theta\le\frac{2+3s}{2c(1+3s)}$, and it follows that
\begin{equation*}
  \rho\ge\frac{s(3s+4)}{4c(1+3s)}\ge0,
\end{equation*}
with $\rho>0$ for all $s\in(0,2]$ and $\rho=\frac{h(h+q)}{r(h+1)}$ at $s=0$. From $\frac{z}{2}\le 1+\frac{3s}{2}$, it also follows that $\theta\le\frac{2}{z}$.

Put $P:=\theta+\frac{2/z-\theta}{r}$. By direct subtraction, we have
\begin{equation*}
  D-\rho P=\frac{w\theta}{2r}\left(\frac{2}{z}-\theta\right)+\frac{2s(r-1)}{r}(\theta^2-\phi)\ge0.
\end{equation*}
Substituting $\theta$ into $rcP-q$, we obtain the following polynomial identity:
\begin{equation*}
  rXz(rcP-q)=d(d-1)s^2+h(h+1)s+2(q-1)\left(2(q-2)-s\right).
\end{equation*}
On $[0,2]$, the right-hand side is nonnegative for $q\ge3$ due to $s\le2$, is equal to $d(d-1)s^2+(h(h+1)-2)s\ge0$ for $q=2$ due to $h\ge j\ge1$, and is equal to $d(d-1)s^2+h(h+1)s\ge0$ for $q=1$. It is strictly positive whenever $s>0$. Recall that $\rho>0$ for $s>0$; then we get that $D\ge\frac{q}{rc}\rho$, with strict inequality $D>\frac{q}{rc}\rho>0$ whenever $s\in(0,2]$.

When $j\ge1$, we have $h\ge j\ge1$ and $G_0\ge0$, which implies that $A\ge\frac{h+1}{h}\frac{G_0}{a_1}-\frac{w}{2}$. By direct expansion, we have
\begin{equation*}
  2hqX\left(\frac{h+1}{h}\frac{G_0}{a_1}-\frac{w}{2}-\frac{rc}{q}\rho\right)
  =2h(q-1)+ds\left(h+4q-6+(h-2)s\right).
\end{equation*}
When $q=1$, we have $h=d-1\ge2$, and hence the right-hand side is nonnegative. When $q\ge2$, we have $h+4q-6+(h-2)s\ge 3-s>0$ on $[0,2]$ and $2h(q-1)\ge2>0$, and it follows that the right-hand side is strictly positive for all $s\in[0,2]$. Thus we get
\begin{equation*}
  A\ge\frac{rc}{q}\rho,\quad
  D\ge\frac{q}{rc}\rho,\quad
  AD\ge\rho^2.
\end{equation*}
It follows that $C_S\ge0$ for all $0\le j\le k$.

When $S=\varnothing$, we have $j=0$ and $q=k$. If either $s\in(0,2]$ or $d>k$, then both $z(2G_1-zG_2)>0$ and $D\ge\frac{q}{rc}\rho>0$ hold, which implies that $C_\varnothing>0$.

At $s=0$ with $j=1$, where $q=k-1\ge2$ and $h=d-q\ge1$, we have $z(2G_1-zG_2)>0$, $A>\frac{r}{q}\rho>0$, and $D\ge\frac{q}{r}\rho>0$. Then $AD>\rho^2$, and every singleton coefficient $C_{\{i\}}$ with $1\le i\le n-2$ satisfies $C_{\{i\}}>0$ at $s=0$.

If $\mu_{n-1}<1$, we take $s=1-\mu_{n-1}\in(0,2]$ and obtain $\widetilde{J}(\mu)\ge C_\varnothing>0$. If $\mu_{n-1}\ge1$, write $\mu_i=1+y_i$ with $y_i\ge0$ for $1\le i\le n-1$, and set
\begin{equation*}
  J(y_1,\ldots,y_{n-1}):=\diag\left(I_{n-2},\sqrt{2+y_{n-1}}\right)\,\widetilde{J}(\mu)\,\diag\left(I_{n-2},\sqrt{2+y_{n-1}}\right).
\end{equation*}
The matrix $J$ is multiaffine of degree at most $k<n-1$ and equivariant under permutations of $(y_1,\ldots,y_{n-1})$. For each monomial $\prod_{m\in T}y_m$ with $T\subset\{1,\ldots,n-1\}$ and $\abs{T}\le k\le n-2$, choose an index outside $T$, permute it to position $n-1$, and set that variable to zero. The coefficient matrix of this monomial in $J$ is then orthogonally congruent to $\diag(I_{n-2},\sqrt{2})\,C_S|_{s=0}\,\diag(I_{n-2},\sqrt{2})$ for some $S\subset\{1,\ldots,n-2\}$ with $\abs{S}=\abs{T}$, and is therefore positive semidefinite.

When $d>k$, the constant term of $J$ is positive definite. When $d=k$, the inequality $\sigma_k(\mu)>0=\sigma_k(\one_{2k-1},-1)$ forces $y_1>0$, and the singleton coefficient of $y_1$ is positive definite. In both cases we have $J(y)>0$, which implies that $\widetilde{J}(\mu)>0$.
\end{proof}

\begin{proposition}\label{prop:LFb-coercive}
Let $k\ge3$ with $n\ge2k$, and suppose that $u\in C^2(\R^n)$ satisfies \eqref{eq:main-pde}, \eqref{eq:s1-s3}, and $0<B<\infty$. For every $d_0\in(0,B)$, there exists $C_0=C_0(n,k,B,d_0)>0$ such that every $\psi\in C^2$ touching $b$ from above at a point $x_0\in\{b>d_0\}$ satisfies
\begin{equation}\label{eq:LFb-grad-bound}
  \LL\psi(x_0)\ge -C_0\abs{D\psi(x_0)}^2.
\end{equation}
\end{proposition}

\begin{proof}
Let $\mathcal{K}_{d_0}$ be the compact set in \eqref{eq:Kd0-def}. For each $A\in\mathcal{K}_{d_0}$, put $\beta_A:=-\lambda_n(A)\in[d_0,B]$ and $\mu(A):=\lambda(A)/\beta_A$. By continuity of $A\mapsto\widetilde{J}(\mu(A))$ on $\mathcal{K}_{d_0}$ and Lemma~\ref{lem:multiaffine-Jtilde}, there exists $\tilde{c}=\tilde{c}(n,k,B,d_0)>0$ such that
\begin{equation*}
  \widetilde{J}\left(\mu(A)\right)\ge\tilde{c}I_{n-1}
  \quad\text{for all }A\in\mathcal{K}_{d_0}.
\end{equation*}

Set $M_1(d_0):=1+M(d_0)/d_0\ge4$, with $M(d_0)$ defined in \eqref{eq:Md0-def}. For every $A\in\mathcal{K}_{d_0}$ with $\lambda_{n-1}(A)>-\beta_A$, each diagonal entry of $\widetilde{D}(\mu(A))$ satisfies $0<\widetilde{D}_{ii}(\mu(A))\le M_1(d_0)$. Setting $c_*:=d_0^{k-2}M_1(d_0)^{-2}\tilde{c}>0$, we deduce from \eqref{eq:Bn-to-Jtilde} that
\begin{equation}\label{eq:Bn-slice-coercive}
  B_n\left(\lambda(A)\right)\left[(v,0)\right]
  \ge d_0^{k-2}\tilde{c}\,\abs{\widetilde{D}(\mu(A))^{-1}v}^2
  \ge c_*\abs{v}^2
  \quad\text{for all }v\in\R^{n-1}.
\end{equation}
For each $A\in\mathcal{K}_{d_0}$ and each $i<j$ in $I$ associated with $\lambda(A)$, choose $v\in\R^{n-1}$ when $\lambda_{n-1}(A)>-\beta_A$, or $w\in\R^{n-2}$ when $\lambda_{n-1}(A)=-\beta_A$, with $i$-th entry $f_j(\lambda(A))$, $j$-th entry $-f_i(\lambda(A))$, and all other entries $0$. By direct substitution into \eqref{eq:Bn-slice-coercive} or \eqref{eq:double-to-Jtilde}, respectively, we obtain $f_i(\lambda(A))f_j(\lambda(A))B_{ijn}(\lambda(A))>0$, and it follows that $B_{ijn}(\lambda(A))>0$ for all such pairs.

Define
\begin{equation*}
  K_0:=\sup_{A\in\mathcal{K}_{d_0}}\sum_{i=1}^{n-1}f_{in}\left(\lambda(A)\right)^2<\infty,\quad
  C_0:=\frac{K_0}{c_*}>0.
\end{equation*}
Let $\psi\in C^2$ touch $b$ from above at $x_0\in\{b>d_0\}$. By Lemma~\ref{lem:Kd0-compact}, $A_0:=D^2u(x_0)\in\mathcal{K}_{d_0}$ satisfies $\lambda_{n-2}(A_0)\ge d_0>0$. Choose orthonormal coordinates at $x_0$ as in Lemma~\ref{lem:LFb-identity}.

If $\lambda_{n-1}(A_0)>-\beta_{A_0}$, then both sums in \eqref{eq:LFb-simple} are nonnegative and $\abs{u_{nnn}(x_0)}=\abs{\partial_n\psi(x_0)}\le\abs{D\psi(x_0)}$. By \eqref{eq:Bn-slice-coercive} and the Cauchy--Schwarz inequality, we obtain
\begin{align*}
  \LL\psi(x_0)&\ge B_n\left(\lambda(A_0)\right)\left[z^{(n)}\right]\\
  &\ge c_*\sum_{i=1}^{n-1}u_{iin}(x_0)^2-2\abs{u_{nnn}(x_0)}K_0^{1/2}\left(\sum_{i=1}^{n-1}u_{iin}(x_0)^2\right)^{1/2}
  \ge -C_0\abs{D\psi(x_0)}^2.
\end{align*}
If $\lambda_{n-1}(A_0)=-\beta_{A_0}$, then the last two sums in \eqref{eq:LFb-double} are nonnegative. Applying \eqref{eq:double-to-Jtilde} to $w=(u_{11n}(x_0),\ldots,u_{n-2,n-2,n}(x_0))^\T$, we get
\begin{equation*}
  \LL\psi(x_0)\ge\beta_{A_0}^{k-2}\tilde{w}^\T\widetilde{J}\left(\mu(A_0)\right)\tilde{w}\ge0\ge -C_0\abs{D\psi(x_0)}^2.\qedhere
\end{equation*}
\end{proof}

\section{The global Legendre transform and rigidity}\label{sec:blowdown}

Suppose that $k\ge3$ with $n\ge2k$, and let $u\in C^2(\R^n)$ satisfy \eqref{eq:main-pde} and \eqref{eq:s1-s3} with $0<B<\infty$, where $b$ and $B$ are defined in \eqref{eq:b-B-def}. By Lemma~\ref{lem:prelim-reg}\textup{(i)}, we have that $u\in C^\infty(\R^n)$. Set $\kappa:=B+2$ and $\bar{u}(x):=u(x)+\frac{\kappa}{2}\abs{x}^2$, and let $w:=\bar{u}^*$ denote the global Legendre transform of $\bar{u}$ on $\R^n$ as in Lemma~\ref{lem:shifted-legendre}\textup{(i)}. Note that $D^2u+\kappa I_n\ge 2I_n$ in $\R^n$. Applying Lemma~\ref{lem:shifted-legendre}\textup{(i)} on $\Omega=\R^n$ with $\tau=1$, we see that $D\bar{u}:\R^n\to\R^n$ is a smooth global diffeomorphism with inverse $Dw$ and
\begin{equation}\label{eq:dual-w-bounds}
  0<D^2w(y)=\left(D^2u(Dw(y))+\kappa I_n\right)^{-1}\le\frac12 I_n
  \quad\text{for all }y\in\R^n.
\end{equation}
Put $\tilde{b}(y):=b(Dw(y))$ for $y\in\R^n$.

\begin{lemma}\label{lem:dual-harnack}
Let $k\ge3$ with $n\ge2k$, and suppose that $u\in C^2(\R^n)$ satisfies \eqref{eq:main-pde}, \eqref{eq:s1-s3}, and $0<B<\infty$. For every $d_0\in(0,B)$, there exists $c_1=c_1(n,k,B,d_0)>0$ such that $D^2w(y)\ge c_1 I_n$ on $\{\tilde{b}>d_0\}$, and for every $d_1\in(d_0,B)$ and $r>0$,
\begin{equation}\label{eq:weak-harnack-decay}
  \lim_{R\to\infty}\abs{\left(R^{-1}\{\tilde{b}\le d_1\}\right)\cap B_r}=0.
\end{equation}
\end{lemma}

\begin{proof}
Let $\mathcal{A}:=\mathcal{A}_u$ be the dual coefficient matrix in \eqref{eq:unified-dual-push} of Lemma~\ref{lem:shifted-legendre}\textup{(ii)}. By Lemma~\ref{lem:Kd0-compact}, we have that $D^2u(Dw(y))\in\mathcal{K}_{d_0}$ for all $y\in\{\tilde{b}>d_0\}$. For every $A\in\mathcal{K}_{d_0}$, we see from \eqref{eq:Kd0-def} that $A+\kappa I_n\ge(\kappa-B)I_n=2I_n$, and $\lambda(A)\in\G_k$ implies that $DF(A)>0$. By compactness of $\mathcal{K}_{d_0}$, there exist constants $0<\lambda_0\le\Lambda_0<\infty$, $c_1>0$, and $M_2>0$ depending only on $(n,k,B,d_0)$ such that on $\{\tilde{b}>d_0\}$,
\begin{equation}\label{eq:dual-ellipticity}
  \lambda_0 I_n\le\mathcal{A}(y)\le\Lambda_0 I_n,\quad
  D^2w(y)\ge c_1 I_n,\quad
  \norm{D^2u(Dw(y))+\kappa I_n}\le M_2.
\end{equation}

Fix $d_1\in(d_0,B)$ and let $C_0$ be as in Proposition~\ref{prop:LFb-coercive}. Set
\begin{equation*}
  C_1:=C_0 M_2^2,\quad
  \gamma:=\frac{C_1+1}{\lambda_0}>0,\quad
  h_0:=1-\e^{-\gamma(B-d_1)}\in(0,1).
\end{equation*}
Note that $\gamma\lambda_0-C_1=1>0$, and define
\begin{equation*}
  h(y):=\min\left\{1-\e^{-\gamma(B-\tilde{b}(y))},\,h_0\right\},\quad y\in\R^n.
\end{equation*}
As $Dw$ maps $\R^n$ onto $\R^n$, we have $\sup_{\R^n}\tilde{b}=B$. Thus $h\in C(\R^n)$ satisfies $0\le h\le h_0$, $\inf_{\R^n}h=0$, and $h=h_0$ on $\{\tilde{b}\le d_1\}$. Recall the extremal Pucci operator $\mathcal{M}^-_{\lambda_0,\Lambda_0}$ from \eqref{eq:pucci-def}. To verify that $\mathcal{M}^-_{\lambda_0,\Lambda_0}(D^2h)\le0$ in $\R^n$ in the viscosity sense, let $\varphi\in C^2$ touch $h$ from below at $y_0\in\R^n$:
\begin{itemize}
  \item If $h(y_0)=h_0$, then $\varphi(y)\le h(y)\le h_0=\varphi(y_0)$ near $y_0$; hence $D^2\varphi(y_0)\le0$ and $\mathcal{M}^-_{\lambda_0,\Lambda_0}(D^2\varphi(y_0))\le0$.
  \item If $h(y_0)<h_0$, then $\tilde{b}(y_0)>d_1>d_0$ and $\varphi(y_0)<h_0<1$. On an open neighborhood $V$ of $y_0$ where $\varphi\le h<1$, define
  \begin{equation*}
    \widetilde{\psi}(y):=B+\gamma^{-1}\log\left(1-\varphi(y)\right),\quad
    \psi(x):=\widetilde{\psi}\left(D\bar{u}(x)\right).
  \end{equation*}
  Note that $\varphi(y)\le 1-\e^{-\gamma(B-\tilde{b}(y))}$ on $V$ with equality at $y_0$. Then $\widetilde{\psi}$ touches $\tilde{b}$ from above at $y_0$, and $\psi$ touches $b$ from above at $x_0:=Dw(y_0)\in\{b>d_0\}$. Recalling $\LL$ from \eqref{eq:L-linearized}, by \eqref{eq:LFb-grad-bound}, \eqref{eq:unified-dual-push}, and $\abs{D\psi(x_0)}\le M_2\abs{D\widetilde{\psi}(y_0)}$, we obtain
  \begin{equation*}
    \sum_{p,q=1}^n\mathcal{A}^{pq}(y_0)\,\partial_{y_p y_q}\widetilde{\psi}(y_0)
    =(\LL\psi)(x_0)\ge -C_0\abs{D\psi(x_0)}^2\ge -C_1\abs{D\widetilde{\psi}(y_0)}^2.
  \end{equation*}
  Differentiating $\varphi(y)=1-\e^{-\gamma(B-\widetilde{\psi}(y))}$ twice at $y_0$ and using \eqref{eq:dual-ellipticity}, we deduce that
  \begin{align*}
    \mathcal{M}^-_{\lambda_0,\Lambda_0}\left(D^2\varphi(y_0)\right)
    &\le\tr\left(\mathcal{A}(y_0)D^2\varphi(y_0)\right)\\
    &=-\gamma\e^{-\gamma(B-\tilde{b}(y_0))}\sum_{p,q=1}^n\mathcal{A}^{pq}(y_0)
      \left(\partial_{y_p y_q}\widetilde{\psi}(y_0)+\gamma\,\partial_{y_p}\widetilde{\psi}(y_0)\partial_{y_q}\widetilde{\psi}(y_0)\right)\\
    &\le -\gamma\e^{-\gamma(B-\tilde{b}(y_0))}(\gamma\lambda_0-C_1)\abs{D\widetilde{\psi}(y_0)}^2\le0.
  \end{align*}
\end{itemize}

Applying the Krylov--Safonov weak Harnack inequality \cite[Theorem~4.8]{CC95} to $h\ge0$ on $B_{2Rr}$ for any $r,R>0$, we obtain constants $\theta,C_{\mathrm{WH}}>0$ depending only on $(n,\lambda_0,\Lambda_0)$ such that
\begin{equation*}
  \abs{\left(R^{-1}\{\tilde{b}\le d_1\}\right)\cap B_r}
  \le h_0^{-\theta}\abs{B_r}\,\frac{1}{\abs{B_{Rr}}}\int_{B_{Rr}}h(y)^\theta\dd y
  \le h_0^{-\theta}\abs{B_r}C_{\mathrm{WH}}^\theta\left(\inf_{B_{Rr}}h\right)^\theta.
\end{equation*}
Sending $R\to\infty$ and using $\inf_{\R^n}h=0$, we obtain \eqref{eq:weak-harnack-decay}.
\end{proof}

\begin{proof}[Proof of Theorems~\ref{thm:main} and~\ref{thm:s1-s3-main}]
For $k=2$, Theorem~\ref{thm:main} follows from Proposition~\ref{prop:low-order-rigidity}\textup{(ii)(a)} with $s=2$ when $n\ge4$, and Theorem~\ref{thm:s1-s3-main} follows from Proposition~\ref{prop:low-order-rigidity}\textup{(ii)(b)} when $n\ge5$.

Assume now that $k\ge3$ and $n\ge2k$. Note that \eqref{eq:2-psh} implies \eqref{eq:s1-s3}, and hence it is enough to prove Theorem~\ref{thm:s1-s3-main}. Let $u\in C^2(\R^n)$ satisfy $\sigma_k(\lambda(D^2u))=1$ in $\R^n$ and \eqref{eq:s1-s3}. By Corollary~\ref{cor:s1s3-semiconvex}, $u$ solves \eqref{eq:main-pde} and satisfies $B<\infty$. If $B=0$, then $u$ is a quadratic polynomial by Lemma~\ref{lem:prelim-reg}\textup{(ii)}. Assume from now on that $0<B<\infty$, set $d_0:=B/3$ and $d_1:=2B/3$, and let $\kappa,\bar{u},w$ be as in \eqref{eq:dual-w-bounds}.

\medskip\noindent\textbf{Step~1.} \textit{Lower Hessian bound for the blow-down of $w$.}
Set $x_0:=Dw(0)\in\R^n$. Then we have $D\bar{u}(x_0)=Du(x_0)+\kappa x_0=0$ and $\bar{u}(x_0)=-w(0)$. For $R>0$, define
\begin{equation*}
  w_R(z):=R^{-2}\left(w(Rz)-w(0)-R x_0\cdot z\right),\quad z\in\R^n.
\end{equation*}
By \eqref{eq:dual-w-bounds}, we have $w_R(0)=0$, $Dw_R(0)=0$, and $0<D^2w_R(z)=D^2w(Rz)\le\frac12 I_n$ on $\R^n$. By the Arzel\`a--Ascoli theorem, there exist $R_j\to\infty$ and a convex function $W\in C^{1,1}_{\loc}(\R^n)$ with $W(0)=0$ and $DW(0)=0$ such that $w_{R_j}\to W$ in $C^1_{\loc}(\R^n)$.

For any $r>0$, nonnegative $\chi\in C_c^\infty(B_r)$, and unit vector $\xi\in\R^n$, define
\begin{equation*}
  E_j:=\left\{z\in B_r:\tilde{b}(R_j z)>d_1\right\}\subset R_j^{-1}\{\tilde{b}>d_0\}.
\end{equation*}
By Lemma~\ref{lem:dual-harnack}, we have $D^2w_{R_j}\ge c_1 I_n$ on $E_j$ for some constant $c_1>0$ independent of $j$, and we also have $D^2w_{R_j}\ge0$ on $B_r\setminus E_j$ and $\abs{B_r\setminus E_j}\to0$ by \eqref{eq:weak-harnack-decay}. Integrating by parts on $w_{R_j}$, we get
\begin{align*}
  \int_{B_r}W(z)\partial_{\xi\xi}\chi(z)\dd z
  &=\lim_{j\to\infty}\int_{B_r}\xi^\T D^2w_{R_j}(z)\xi\,\chi(z)\dd z\\
  &\ge\liminf_{j\to\infty}c_1\int_{E_j}\chi(z)\dd z
  =c_1\int_{B_r}\chi(z)\dd z.
\end{align*}
From the upper bound $D^2w_{R_j}\le\frac12 I_n$, we obtain the corresponding upper inequality. Recall that $W\in C^{1,1}_{\loc}(\R^n)$; it follows that $c_1\le\xi^\T D^2W\xi\le\frac12$ a.e.\ on $\R^n$ for each unit vector $\xi\in\R^n$. Ranging $\xi$ over a countable dense subset of the unit sphere and using continuity in $\xi$, we obtain
\begin{equation}\label{eq:W-hess-ae}
  c_1 I_n\le D^2W(z)\le\frac12 I_n \quad\text{for a.e.\ }z\in\R^n.
\end{equation}

\medskip\noindent\textbf{Step~2.} \textit{Legendre conjugate limit $U$ and global $L^\infty$ Hessian bounds.}
For each $R>0$, define
\begin{align*}
  \bar{u}_R(p)&:=R^{-2}\left(\bar{u}(x_0+Rp)-\bar{u}(x_0)\right),\\
  u_R(p)&:=R^{-2}\left(u(x_0+Rp)-u(x_0)-R\,Du(x_0)\cdot p\right).
\end{align*}
Using $\kappa x_0=-Du(x_0)$, $\bar{u}=w^*$, and $\bar{u}(x_0)=-w(0)$, we have $\bar{u}_R(p)=u_R(p)+\frac{\kappa}{2}\abs{p}^2$ and
\begin{align*}
  w_R^*(p)
  &=\sup_{z\in\R^n}\left(p\cdot z-R^{-2}\left(w(Rz)-w(0)-Rx_0\cdot z\right)\right)\\
  &=R^{-2}\sup_{y\in\R^n}\left(y\cdot(x_0+Rp)-w(y)\right)+R^{-2}w(0)=\bar{u}_R(p).
\end{align*}

Mollifying $W$ and passing to the limit via \eqref{eq:W-hess-ae} shows that for all $z,z_0\in\R^n$,
\begin{equation}\label{eq:W-quad-sandwich}
  \frac{c_1}{2}\abs{z-z_0}^2\le W(z)-W(z_0)-DW(z_0)\cdot(z-z_0)\le\frac14\abs{z-z_0}^2.
\end{equation}
In particular, $W(z)\ge\frac{c_1}{2}\abs{z}^2$ on $\R^n$. For each $M>0$, set $\rho_M:=4M/c_1+1$ and apply Lemma~\ref{lem:shifted-legendre}\textup{(iii)} on $\overline{B_{\rho_M}}$ with $c_0=c_1$ and $r=M<c_1\rho_M/4$. By convexity on $\R^n$, any interior maximizer in $B_{\rho_M}$ is also a global maximizer on $\R^n$, and it follows that $w_{R_j}^*\to W^*$ uniformly on $\overline{B_M}$. Setting $U:=W^*-\frac{\kappa}{2}\abs{\cdot}^2$, we obtain that
\begin{equation*}
  u_{R_j}\to U \quad\text{locally uniformly on }\R^n,
\end{equation*}
with $U(0)=0$; we will verify next that $DU(0)=0$.

For each $p\in\R^n$, coercivity $W(z)-p\cdot z\to\infty$ as $\abs{z}\to\infty$ and strict convexity in \eqref{eq:W-quad-sandwich} ensure a unique maximizer $z(p)\in\R^n$ achieving $W^*(p)=p\cdot z(p)-W(z(p))$, characterized by $DW(z(p))=p$, with $z(0)=0$. Applying \eqref{eq:W-quad-sandwich} at $z_0=z(p_2)$ and taking the supremum of $p_1\cdot z-W(z)$ over $z\in\R^n$, we obtain
\begin{equation*}
  \abs{p_1-p_2}^2\le W^*(p_1)-W^*(p_2)-z(p_2)\cdot(p_1-p_2)\le\frac{1}{2c_1}\abs{p_1-p_2}^2
  \quad\text{for all }p_1,p_2\in\R^n.
\end{equation*}
This shows that $W^*$ is differentiable everywhere on $\R^n$ with $DW^*(p)=z(p)$. Adding the lower bound in \eqref{eq:W-quad-sandwich} at $(z,z_0)=(z(p_1),z(p_2))$ and $(z(p_2),z(p_1))$, we get
\begin{equation*}
  c_1\abs{z(p_1)-z(p_2)}^2\le(p_1-p_2)\cdot\left(z(p_1)-z(p_2)\right),
\end{equation*}
which implies that $\abs{DW^*(p_1)-DW^*(p_2)}\le c_1^{-1}\abs{p_1-p_2}$. Thus we have that $W^*\in C^{1,1}_{\loc}(\R^n)$ with $2I_n\le D^2W^*\le c_1^{-1}I_n$ a.e.\ on $\R^n$. Subtracting $\frac{\kappa}{2}\abs{p}^2$, we see that $U\in C^{1,1}_{\loc}(\R^n)$ satisfies $DU(0)=0$ and
\begin{equation}\label{eq:U-hess-bound}
  -BI_n\le D^2U(p)\le(c_1^{-1}-\kappa)I_n \quad\text{for a.e.\ }p\in\R^n.
\end{equation}

\medskip\noindent\textbf{Step~3.} \textit{Viscosity equation on $\Sym(n)$ and Savin's small perturbation theorem.}
Put $M_\infty:=\max\{B,\abs{c_1^{-1}-\kappa}\}$, and let $\mathcal{E}:=\mathcal{E}_1$ and $\widehat{\mathcal{E}}:=\widehat{\mathcal{E}}_{1,M_\infty+1}$ be as in Lemma~\ref{lem:implicit-tau-global}. For $G\in\{\mathcal{E},\widehat{\mathcal{E}}\}$, both sets
\begin{equation*}
  \mathcal{F}_+(G):=\left\{M\in\Sym(n):G(M)\ge0\right\},\quad
  \mathcal{F}_-(G):=\left\{M\in\Sym(n):G(-M)\le0\right\}
\end{equation*}
are closed and preserved under addition of positive semidefinite matrices. Note that $\tr D\mathcal{E}=1$ on $\Sym(n)$ by \eqref{eq:DEtau-formula}, and from \eqref{eq:Ehat-trunc} it follows that $G(tI_n)=G(0)+t$ for all $t\in\R$. Thus $\mathcal{F}_+(G)$ and $\mathcal{F}_-(G)$ are nonempty proper subsets of $\Sym(n)$, and hence are Dirichlet sets in the sense of \cite[Definition~3.1]{HL09}.

From $D^2u_{R_j}(p)=D^2u(x_0+R_j p)$, we have that $\mathcal{E}(D^2u_{R_j})=0$ in $\R^n$. By \cite[Remark~4.9]{HL09}, the functions $u_{R_j}$ and $-u_{R_j}$ are viscosity subsolutions for $\mathcal{F}_+(\mathcal{E})$ and $\mathcal{F}_-(\mathcal{E})$, respectively. Local uniform convergence $u_{R_j}\to U$ preserves both properties by \cite[Section~4, property~$(5')$]{HL09}, and at every point where $U$ is twice differentiable we obtain by \cite[Section~4, property~(7)]{HL09} that
\begin{equation*}
  D^2U\in\mathcal{F}_+(\mathcal{E})\quad\text{and}\quad -D^2U\in\mathcal{F}_-(\mathcal{E}),
\end{equation*}
that is, $\mathcal{E}(D^2U)=0$. As $U\in C^{1,1}_{\loc}(\R^n)$ is twice differentiable almost everywhere on $\R^n$, it follows from \eqref{eq:U-hess-bound} and $\widehat{\mathcal{E}}=\mathcal{E}$ on $\{H:\norm{H}\le M_\infty+1\}$ that
\begin{equation*}
  \widehat{\mathcal{E}}\left(D^2U\right)=\mathcal{E}\left(D^2U\right)=0
  \quad\text{a.e.\ in }\R^n.
\end{equation*}

Note that both $U$ and $-U$ belong to $C^{1,1}_{\loc}(\R^n)$ and are locally semiconvex. Applying \cite[Corollary~7.5 and Remark~4.9]{HL09}, see also \cite[Lemma~2.4]{QYZZ26}, to $U$ for $\mathcal{F}_+(\widehat{\mathcal{E}})$ and to $-U$ for $\mathcal{F}_-(\widehat{\mathcal{E}})$, we obtain the two viscosity inequalities for $\widehat{\mathcal{E}}(D^2U)=0$ in $\R^n$: any upper test $\phi$ for $U$ satisfies $\widehat{\mathcal{E}}(D^2\phi)\ge0$ at the contact point, and for any lower test $\psi$, the function $-\psi$ touches $-U$ from above, which implies that $-D^2\psi\in\mathcal{F}_-(\widehat{\mathcal{E}})$ and $\widehat{\mathcal{E}}(D^2\psi)\le0$. As $\widehat{\mathcal{E}}$ is concave and globally uniformly elliptic, the interior Evans--Krylov estimate \cite[Theorem~6.6]{CC95} implies that $U\in C^{2,\alpha}_{\loc}(\R^n)$. By continuity, we have that $\mathcal{E}(D^2U)=0$ and $\norm{D^2U}\le M_\infty$ throughout $\R^n$, and hence $U$ solves \eqref{eq:main-pde} with globally bounded Hessian. By Lemma~\ref{lem:prelim-reg}\textup{(ii)}, $U(0)=0$, and $DU(0)=0$, we deduce that $U(p)=\frac12 p^\T A_0 p$ for some constant matrix $A_0$ with $\mathcal{E}(A_0)=0$.

Set $v_j:=u_{R_j}-U$, which solves $\mathcal{E}(A_0+D^2v_j)=0$ in $B_2$ with $\norm{v_j}_{L^\infty(B_2)}\to0$. By Lemma~\ref{lem:implicit-tau-global}, the fixed operator $M\mapsto\mathcal{E}(A_0+M)$ vanishes at zero, is smooth and degenerate elliptic on $\Sym(n)$, and is uniformly elliptic near zero. Applying Savin's small perturbation theorem \cite[Theorem~1.3]{Savin07} to $z\mapsto\frac14 v_j(2z)$ on $B_1$ and scaling back, we obtain constants $\alpha\in(0,1)$ and $C_{\mathrm{S}}>0$ independent of $j$ such that
\begin{equation*}
  [D^2u_{R_j}]_{C^\alpha(B_1)}=[D^2v_j]_{C^\alpha(B_1)}\le C_{\mathrm{S}}
\end{equation*}
for all sufficiently large $j$. For any $x,x'\in\R^n$, evaluating at $p=R_j^{-1}(x-x_0)$ and $p'=R_j^{-1}(x'-x_0)$ in $B_1$ for large $j$, we obtain
\begin{equation*}
  \norm{D^2u(x)-D^2u(x')}=\norm{D^2u_{R_j}(p)-D^2u_{R_j}(p')}\le C_{\mathrm{S}} R_j^{-\alpha}\abs{x-x'}^\alpha\to0
  \quad\text{as }j\to\infty.
\end{equation*}
It follows that $D^2u$ is constant on $\R^n$, and therefore $u$ is a quadratic polynomial.
\end{proof}

\bigskip\noindent\textbf{AI declaration.}
During the preparation of this paper, the authors used GPT-6.3 Astra and Gemini Carbon to explore and check mathematical calculations in the proofs, as well as to assist with language editing and proof organization. Motivated by Liouville theorems for the supercritical special Lagrangian equation, the authors conceived the idea of studying this problem via plurisubharmonicity and proposed the $2$-plurisubharmonic condition. The authors have verified all results and take full responsibility for all mathematical content in this paper.

\end{document}